\documentclass[11pt]{article}

\usepackage[margin=1.15in]{geometry}
\usepackage{amsmath,amsthm,amssymb,bbm,bm}
\usepackage[bookmarksnumbered=true,pagebackref]{hyperref}
\usepackage{tocbibind}
\usepackage{enumitem}
\usepackage{mleftright}
\usepackage{graphicx,caption,subcaption,mathtools}
\usepackage{xurl}
\mathtoolsset{showonlyrefs}

\newtheorem{theorem}{Theorem}
\newtheorem*{theorem*}{Theorem}
\newtheorem{proposition}{Proposition}
\newtheorem{lemma}{Lemma}
\newtheorem{corollary}{Corollary}

\theoremstyle{remark}
\newtheorem{remark}{Remark}

\theoremstyle{definition}
\newtheorem{definition}{Definition}

\newtheoremstyle{notes}{3pt}{3pt}{}{}{\bfseries}{:}{.4em}{}
\theoremstyle{notes}
\newtheorem*{keywords}{Keywords}
\newtheorem*{subjclass}{AMS MSC 2020}

\newcommand{\D}[1]{\mathop{\mathrm{d}#1}}
\DeclareMathOperator{\conv}{CH}
\DeclareMathOperator{\hull}{TH}
\DeclareMathOperator{\strh}{StH}
\DeclareMathOperator{\shull}{SiH}
\DeclareMathOperator{\erfc}{erfc}
\DeclareMathOperator{\sech}{sech}
\DeclareMathOperator{\arcosh}{arcosh}

\usepackage[disable]{todonotes} 
\usepackage{comment}
\title{Swallowing times for the convex, star, and sight hulls of planar Brownian motion}

\author{
David Kramer-Bang \footnote{Department of Mathematics, Aarhus University, DK}
\\
\href{mailto:bang@math.au.dk}{\texttt{{\small bang@math.au.dk}}}
\and
Hugo Panzo\footnote{Department of Mathematics and Statistics, Saint Louis University, USA}
\\ 
\href{mailto:hugo.panzo@slu.edu}{\texttt{{\small hugo.panzo@slu.edu}}}
\and
Stjepan \v{S}ebek\footnote{University of Zagreb Faculty of Electrical Engineering and Computing, HR}
\\ 
\href{mailto:stjepan.sebek@fer.unizg.hr}{\texttt{{\small stjepan.sebek@fer.unizg.hr}}}
}

\date{\today}

\begin{document}

\maketitle

\begin{abstract}
We study the first time at which a prescribed point is swallowed by the convex and star hulls of planar Brownian motion, and similarly for a less-studied hull known as the \emph{sight} or \emph{ray hull}. This hull consists of the trace of the path together with all points that ``see'' the trace in every direction. As an application of our results, we prove that the expected areas of the sight hulls of planar Brownian motion and bridge are $\frac{3\pi}{8}-\frac{1}{2}$ and $\frac{5\pi}{24}$, respectively. We also derive the coverage probability functions in addition to the one-point marginal distributions of the radial functions of all three of these hulls for both planar Brownian motion and bridge, thereby recovering a recent result of Kabluchko in the convex hull case.
\end{abstract}

\begin{keywords}
angular range; Brownian bridge; convex hull; coverage probability; planar Brownian motion; sight hull; swallowing time; winding process.
\end{keywords}

\begin{subjclass}
Primary 60D05, 60J65; Secondary 60E10, 52A22.
\end{subjclass}

\section{Introduction and main results}\label{sec:introduction}

Let $\boldsymbol{W}=(\boldsymbol{W}_t:t\geq 0)$ be standard planar Brownian motion starting at $\boldsymbol{0}$, and write
\[
\boldsymbol{W}_{[0,t]}:=\{\boldsymbol{W}_s:0\leq  s\leq  t\}
\]
for its trace up to time $t$. The convex hull of this trace is a classical random convex set with a rich literature\todo{cite a few historical papers?} studying its geometric and quantitative properties. Moreover, the application to $\boldsymbol{W}_{[0,t]}$ of other notions of planar hull such as the topological and star hull has recently been investigated in \cite{star_hull}. The purpose of the present paper is to study these hulls from a stopping-time point of view. In other words, rather than fixing a time and asking which points are contained in the hull, we fix a point and ask at what time it first enters the growing hull.

For a compact set $\mathcal{K}\subset\mathbb R^2$ containing the origin, let $\hull(\mathcal{K})$, $\strh(\mathcal{K})$, and $\conv(\mathcal{K})$ denote its topological, star, and convex hull, respectively. The convex and star hulls of $\mathcal{K}$ are the smallest convex and starshaped (with respect to the origin) sets, respectively, that contain $\mathcal{K}$. On the other hand, the topological hull of $\mathcal{K}$ is, loosely speaking, $\mathcal{K}$ together with all points in $\mathbb{R}^2$ that it disconnects from infinity. In this paper, we initiate the probabilistic study of a fourth hull of $\mathcal{K}$, the so-called \emph{sight hull} \cite{Thurston}, also known as the \emph{ray hull} \cite[Section 7]{ray_hull}. The sight hull $\shull(\mathcal{K})$ consists of $\mathcal{K}$ together with all points in $\mathbb{R}^2$ from which $\mathcal{K}$ is visible in every direction. See Section \ref{sec:geometry} for precise definitions of all of these hulls and some comments on the history of the sight hull and the sight vs.~ray terminology. We prove in Lemma \ref{lem:inclusions} below that 
\begin{equation}\label{eq:inclusions}
\mathcal{K}\subset\hull(\mathcal{K})\subset\shull(\mathcal{K})\subset\strh(\mathcal{K})\subset\conv(\mathcal{K}).
\end{equation}
Thus, the sight hull lies naturally between the topological and star hulls. In fact, our original motivation for studying the sight hull was to obtain an upper bound for the expected area of the topological hull of planar Brownian motion; see Theorem \ref{thm:expected_areas} below. The inclusion chain is further illustrated in Figure~\ref{fig:hull-comparison} below, where we see the hull area growing when considering the various hulls drawn for the same path. 

The term \emph{swallowing} comes from the SLE literature. Indeed, Rohde and Schramm \cite{Rohde_Schramm} say that a point is swallowed when it enters the SLE hull without lying on the trace, and call the first such time the swallowing time of the point. The underlying idea of first entry extends naturally to various other families of nondecreasing hulls. Accordingly, for $\boldsymbol z\neq\boldsymbol{0}$, define the swallowing times of the convex, sight, and star hulls by
\begin{equation}\label{eq:winding_swallowing}
T_\mathrm{C}(\boldsymbol{z}):=\inf\mleft\{t\geq 0:\boldsymbol{z}\in\conv(\boldsymbol{W}_{[0,t]})\mright\},\quad
T_\mathrm{Si}(\boldsymbol{z}):=\inf\mleft\{t\geq 0:\boldsymbol{z}\in\shull(\boldsymbol{W}_{[0,t]})\mright\}, 
\end{equation}
\begin{equation}\label{eq:star_swallowing}
\text{and}\quad
T_\mathrm{St}(\boldsymbol{z}):=\inf\mleft\{t\geq 0:\boldsymbol{z}\in\strh(\boldsymbol{W}_{[0,t]})\mright\}.
\end{equation}
The geometric distinction between these three swallowing times is especially simple. For the convex and sight hulls, swallowing occurs when the angular winding range about the point $\boldsymbol{z}$ first reaches $\pi$ or $2\pi$, respectively, while for the star hull, swallowing occurs when the winding angle itself first hits $-\pi$ or $\pi$. 

Write $\boldsymbol{e}_1=(1,0)$ and abbreviate $T_\mathrm{C}:=T_\mathrm{C}(\boldsymbol{e}_1)$, and $T_\mathrm{Si}:=T_\mathrm{Si}(\boldsymbol{e}_1)$, and $T_\mathrm{St}:=T_\mathrm{St}(\boldsymbol{e}_1)$. Brownian scaling allows us to focus on swallowing $\boldsymbol{e}_1$ instead of a generic point $\boldsymbol{z}$ via the identities
\[
T_\mathrm{C}(\boldsymbol{z})\stackrel{d}{=}|\boldsymbol{z}|^2\, T_\mathrm{C},
\quad T_\mathrm{Si}(\boldsymbol{z})\stackrel{d}{=}|\boldsymbol{z}|^2\, T_\mathrm{Si}, \quad \text{and}\quad T_\mathrm{St}(\boldsymbol{z})\stackrel{d}{=}|\boldsymbol{z}|^2\, T_\mathrm{St}.
\]
Our first main results are the following distributional identities for these swallowing times.

\begin{theorem}\label{thm:swallowing-factorizations}
Let the swallowing times of the convex, star, and sight hulls be defined as in \eqref{eq:winding_swallowing} and \eqref{eq:star_swallowing}. Moreover, let $\mathsf{A}$, $\mathsf{C}$, and $\mathsf{Z}$ be mutually independent arcsine, standard Cauchy, and standard normal random variables, respectively. Then we have the distributional factorizations
\[
T_\mathrm{C}\stackrel{d}{=}\frac{1}{\mathsf{A}\, \mathsf{Z}^2}, \qquad  T_\mathrm{St}\stackrel{d}{=}\frac{1}{\mathsf{A}^2\, \mathsf{Z}^2}, \qquad\text{and}\qquad T_\mathrm{Si}\stackrel{d}{=}\frac{1}{\mathsf{A}^2\mleft(1\wedge\mathsf{C}^2\mright)^2 \mathsf{Z}^2}.
\]
\end{theorem}

The swallowing time is not a well-defined quantity for the hull of a fixed-duration path such as that of planar Brownian bridge. For the hulls of these paths we instead study the \emph{radial distance}, which is the focus of our next main result. Recall that for the hull of a rotationally invariant random path such as planar Brownian motion or bridge, the radial distance is simply the one-point marginal distribution of the radial function of the hull. See \eqref{eq:radial_function} for the definition of the radial function of an arbitrary planar set. Let $(\boldsymbol{B}_t:0\leq t\leq 1)$ be standard planar Brownian bridge starting and ending at $\boldsymbol{0}$. For any hull type $\mathrm{X}\in\{\mathrm{T,Si,St,C}\}$, we define the radial distances of planar Brownian motion and bridge by
\begin{equation}\label{eq:radial_distance}
\begin{split}
R_\mathrm{X}^\mathrm{BM}&:=\sup\mleft\{\rho\geq 0:(\rho,0)\in \mathrm{XH}(\boldsymbol{W}_{[0,1]})\mright\},\\
R_\mathrm{X}^\mathrm{BB}&:=\sup\mleft\{\rho\geq 0:(\rho,0)\in \mathrm{XH}(\boldsymbol{B}_{[0,1]})\mright\}.
\end{split}
\end{equation}
While the following distributional factorizations for the radial distances of both convex hulls and the bridge's star hull follow immediately from \cite[Lemmas 2.5 and 2.9]{Kabluchko} and \cite[Theorem 1.7]{star_hull}, respectively, our results for the other hulls are new and we feel that stating all of these identities together for comparison's sake is worthwhile.

\begin{theorem}\label{thm:radial_distance}
Let the radial distances of the hulls of planar Brownian motion and bridge be defined as in \eqref{eq:radial_distance}. Moreover, let $\mathsf{A}$, $\mathsf{E}$, $\mathsf{U}$, and $\mathsf{Z}$ be mutually independent arcsine, exponential with mean $1$, uniform on $[0,1]$, and standard normal random variables, respectively.
\begin{enumerate}[label=(\roman*)]

    \item For the convex hulls, we have the distributional factorizations
    \[
    R_\mathrm{C}^\mathrm{BM}\stackrel{d}{=}\sqrt{\mathsf{A}}\,|\mathsf{Z}| \qquad\text{and}\qquad R_\mathrm{C}^\mathrm{BB}\stackrel{d}{=}\sqrt{2\mathsf{U}(1-\mathsf{U})\mathsf{E}}.
    \]
    
    \item For the other hulls, we have the almost sure identities and distributional factorizations
    \[
    R_\mathrm{T}^\mathrm{BM}\,\stackrel{a.s.}{=}\,R_\mathrm{Si}^\mathrm{BM}\,\stackrel{a.s.}{=}\,R_\mathrm{St}^\mathrm{BM}\stackrel{d}{=}\mathsf{A}\,|\mathsf{Z}| 
        \qquad\text{and}\qquad 
    R_\mathrm{T}^\mathrm{BB}\,\stackrel{a.s.}{=}\,R_\mathrm{Si}^\mathrm{BB}\,\stackrel{a.s.}{=}\,R_\mathrm{St}^\mathrm{BB}\stackrel{d}{=}\frac{1}{2}|\mathsf{Z}|.
    \]
    
\end{enumerate}
\end{theorem}

Since the convex and star hulls are both starshaped sets with respect to the origin, we can use the rotational invariance of planar Brownian motion and bridge along with Tonelli's theorem and polar coordinates to calculate the expected areas of these hulls in terms of the second moment of the radial distance; see Theorem \ref{thm:expected_areas} below for these expected areas. However, the sight and topological hulls are in general not starshaped with respect to the origin, so they have smaller expected areas than the star hull despite almost surely having the same radial distances. For the sight and topological hulls, the natural quantity with which to calculate the expected area is the \emph{coverage probability}.\todo{cite Molchanov} Towards this end, for any hull type $\mathrm{X}\in\{\mathrm{T,Si,St,C}\}$, we define the \emph{coverage functions} for planar Brownian motion and bridge by
\begin{equation}\label{eq:coverage}
c_\mathrm{X}^\mathrm{BM}(\boldsymbol{z}):=\mathbb{P}\mleft(\boldsymbol{z}\in \mathrm{XH}(\boldsymbol{W}_{[0,1]})\mright)
\qquad \text{and} \qquad
c_\mathrm{X}^\mathrm{BB}(\boldsymbol{z}):=\mathbb{P}\mleft(\boldsymbol{z}\in \mathrm{XH}(\boldsymbol{B}_{[0,1]})\mright).
\end{equation}

Our next result identifies the coverage functions for three of the four types of hulls and for both planar Brownian motion and bridge. This recovers another recent result of Kabluchko, who identified the convex hull coverage functions of both processes using a markedly different support-function approach; see \cite{Kabluchko}. The coverage functions for the star and sight hulls are new results for both processes, though in the case of the star hull these are simple corollaries of \cite[Theorem 1.7]{star_hull}. The statements require three special functions, namely, the modified Bessel function of the second kind of order $\nu\in\mathbb{R}$, the complementary error function, and the exponential integral; see \cite{DLMF} for the respective integral representations
\begin{align*}
K_\nu(x)&=\int_0^\infty e^{-x\cosh u}\cosh(\nu u)\D{u},\quad x>0,\\
\erfc(x)&=\frac{2}{\sqrt{\pi}}\int_x^\infty e^{-u^2}\D{u},\quad x\geq 0,\\
E_1(x)&=\int_x^\infty\frac{e^{-u}}{u}\D{u},\quad x>0.
\end{align*}

\begin{theorem}\label{thm:coverage}
Let the coverage functions of the various hulls be defined as in \eqref{eq:coverage}.
\begin{enumerate}[label=(\roman*)]

\item For planar Brownian motion starting at the origin, we have 
    \[
    c_\mathrm{C}^\mathrm{BM}(\boldsymbol{z})=\frac{\sqrt{2}}{\pi^{3/2}}\int_{|\boldsymbol{z}|}^\infty e^{-\frac{x^2}{4}}K_0\mleft(\frac{x^2}{4}\mright)\D{x},
    \qquad
    c_\mathrm{St}^\mathrm{BM}(\boldsymbol{z})=\frac{1}{\pi^{3/2}}\int_{|\boldsymbol{z}|}^\infty e^{-\frac{x^2}{4}}K_\frac{1}{4}\mleft(\frac{x^2}{4}\mright)\D{x},
    \]
    \[
    \text{and}\qquad
    c_\mathrm{Si}^\mathrm{BM}(\boldsymbol{z})=\frac{1}{2}c_\mathrm{St}^\mathrm{BM}(\boldsymbol{z})+\frac{1}{\pi^2}\int_1^\infty\frac{\arcosh x}{x\sqrt{x+1}}\erfc\mleft(\frac{|\boldsymbol{z}|\,x}{\sqrt{2}}\mright)\D{x}. 
    \]

\item For planar Brownian bridge starting and ending at the origin, we have
    \[
    c_\mathrm{C}^\mathrm{BB}(\boldsymbol{z})=|\boldsymbol{z}|^2 e^{-|\boldsymbol{z}|^2}\mleft(K_1(|\boldsymbol{z}|^2)-K_0(|\boldsymbol{z}|^2)\mright),
    \qquad
    c_\mathrm{St}^\mathrm{BB}(\boldsymbol{z})=\erfc\mleft(\sqrt{2}\,|\boldsymbol{z}|\mright),
    \]
    \[
    \text{and}\qquad
    c_\mathrm{Si}^\mathrm{BB}(\boldsymbol{z})=\frac{1}{2}c_\mathrm{C}^\mathrm{BB}(\boldsymbol{z})+\frac{1}{2}c_\mathrm{St}^\mathrm{BB}(\boldsymbol{z})-\frac{|\boldsymbol{z}|}{\sqrt{2\pi}}E_1\mleft(2|\boldsymbol{z}|^2\mright). 
    \]

\end{enumerate}
\end{theorem}

Our last main result computes the expected areas of all but one of the eight hulls mentioned. With the exception of the sight hulls and the concomitant upper bound on the expected area of the topological hull of planar Brownian motion, all of these results have appeared in the literature before. Indeed, the expected areas of the convex hulls of planar Brownian motion and bridge were first computed in \cite{El_Bachir} and \cite{Majumdar}, respectively, while that of the topological hull of planar Brownian bridge was treated in \cite{Garban_Ferreras}. More recently, the expected areas of both star hulls along with a weaker upper bound on that of the topological hull were computed in \cite{star_hull}. \todo{mention top hull Monte Carlo estimate from the star hull paper}

\begin{theorem}\label{thm:expected_areas}
Let the convex, star, sight, and topological hulls be defined as in Section \ref{sec:geometry}. 
\begin{enumerate}[label=(\roman*)]

\item Consider the planar Brownian motion $(\boldsymbol{W}_t:0\leq t\leq 1)$ starting at $\boldsymbol{0}$. Then we have the expected areas
    \[
    \mathbb{E}\mleft[\mathrm{area}\mleft(\conv(\boldsymbol{W}_{[0,1]})\mright)\mright]=\frac{\pi}{2},
    \qquad \mathbb{E}\mleft[\mathrm{area}\mleft(\strh(\boldsymbol{W}_{[0,1]})\mright)\mright]=\frac{3\pi}{8},
    \]
    \[
    \text{and} \qquad \mathbb{E}\mleft[\mathrm{area}\mleft(\shull(\boldsymbol{W}_{[0,1]})\mright)\mright]=\frac{3\pi}{8}-\frac{1}{2}.
    \]
    Consequently, the expected area of the topological hull has the upper bound
    \[
    \mathbb{E}\mleft[\mathrm{area}\mleft(\hull(\boldsymbol{W}_{[0,1]})\mright)\mright]
    \leq \frac{3\pi}{8}-\frac{1}{2}.
    \]

\item Consider the planar Brownian bridge $(\boldsymbol{B}_t:0\leq t\leq 1)$ starting and ending at $\boldsymbol{0}$. Then we have the expected areas
    \[
    \mathbb{E}\mleft[\mathrm{area}\mleft(\conv(\boldsymbol{B}_{[0,1]})\mright)\mright]=\frac{\pi}{3},
    \qquad \mathbb{E}\mleft[\mathrm{area}\mleft(\strh(\boldsymbol{B}_{[0,1]})\mright)\mright]=\frac{\pi}{4},
    \]
    \[
    \mathbb{E}\mleft[\mathrm{area}\mleft(\shull(\boldsymbol{B}_{[0,1]})\mright)\mright]=\frac{5\pi}{24},
    \qquad \text{and} \qquad \mathbb{E}\mleft[\mathrm{area}\mleft(\hull(\boldsymbol{B}_{[0,1]})\mright)\mright]=\frac{\pi}{5}.
    \]
    
\end{enumerate}
\end{theorem}

\begin{remark}
Regarding the expected area of $\hull(\boldsymbol{W}_{[0,1]})$, we can compare our upper bound of $\frac{3\pi}{8}-\frac{1}{2}\approx 0.678097$ to the Monte Carlo estimate of $0.5911$ mentioned in \cite[Section 5]{star_hull}. Calculating the exact expected area of this object seems to be a difficult question. See the Mathematics Stack Exchange and MathOverflow posts \cite{Dominik, Nate} for some further discussions. 
\end{remark}

\todo{Write this last.}

\begin{figure}[htp]
  \centering
  \captionsetup{font=small}
  \captionsetup[subfigure]{font=small,skip=2pt}

  \begin{subfigure}[t]{0.48\textwidth}
    \centering
    \includegraphics[width=\linewidth]{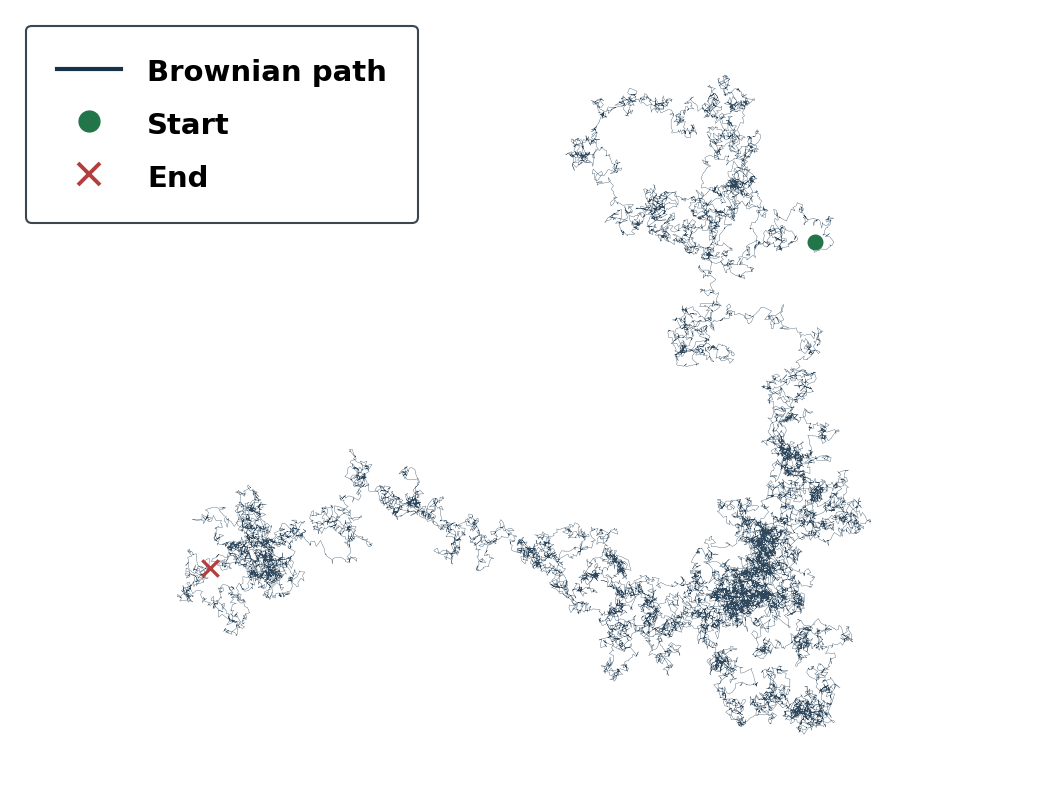}
    \caption{Path $\mathcal K$.}
    \label{fig:hull-comparison-path}
  \end{subfigure}

  \par\medskip

  \begin{subfigure}[t]{0.48\textwidth}
    \centering
    \includegraphics[width=\linewidth]{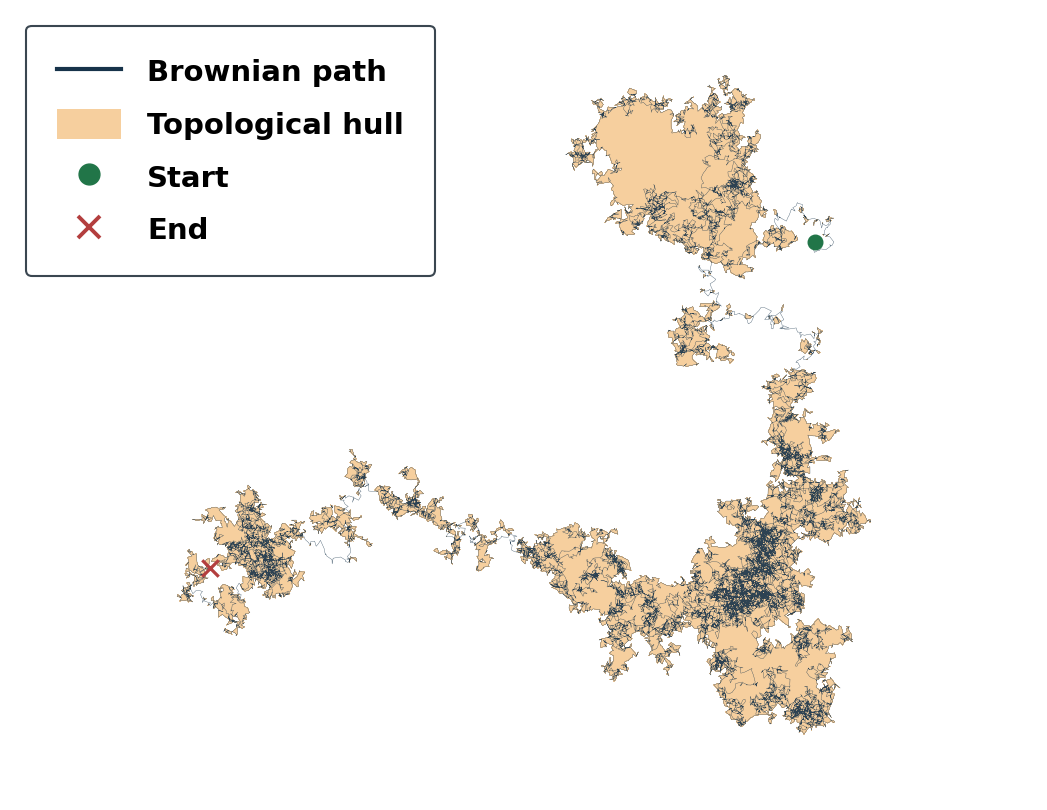}
    \caption{Topological hull $\hull(\mathcal K)$.}
    \label{fig:hull-comparison-topological}
  \end{subfigure}\hfill
  \begin{subfigure}[t]{0.48\textwidth}
    \centering
    \includegraphics[width=\linewidth]{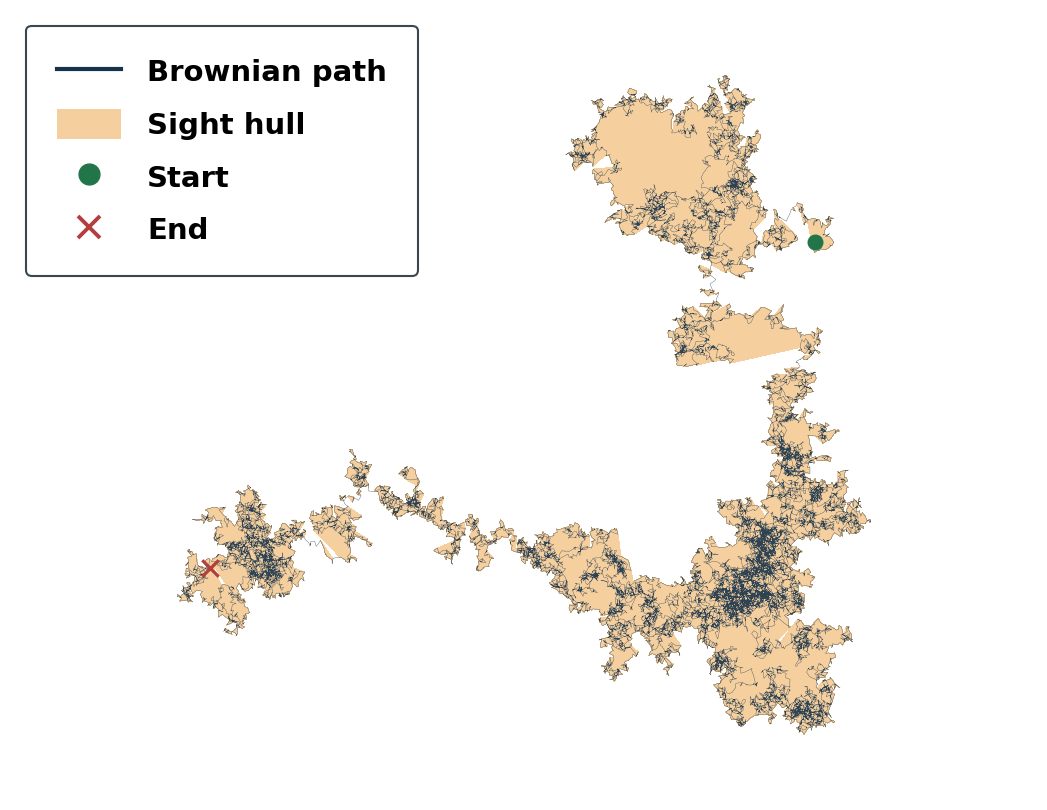}
    \caption{Sight hull $\shull(\mathcal K)$.}
    \label{fig:hull-comparison-sight}
  \end{subfigure}

  \par\medskip

  \begin{subfigure}[t]{0.48\textwidth}
    \centering
    \includegraphics[width=\linewidth]{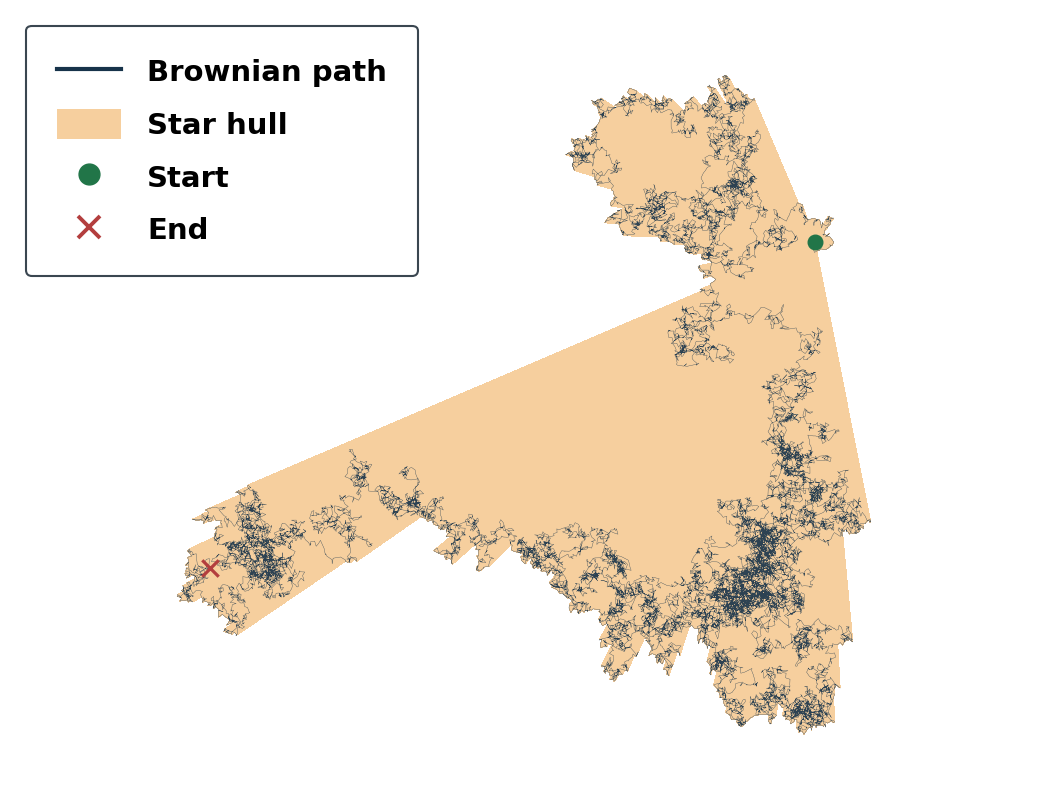}
    \caption{Star hull $\strh(\mathcal K)$.}
    \label{fig:hull-comparison-star}
  \end{subfigure}\hfill
  \begin{subfigure}[t]{0.48\textwidth}
    \centering
    \includegraphics[width=\linewidth]{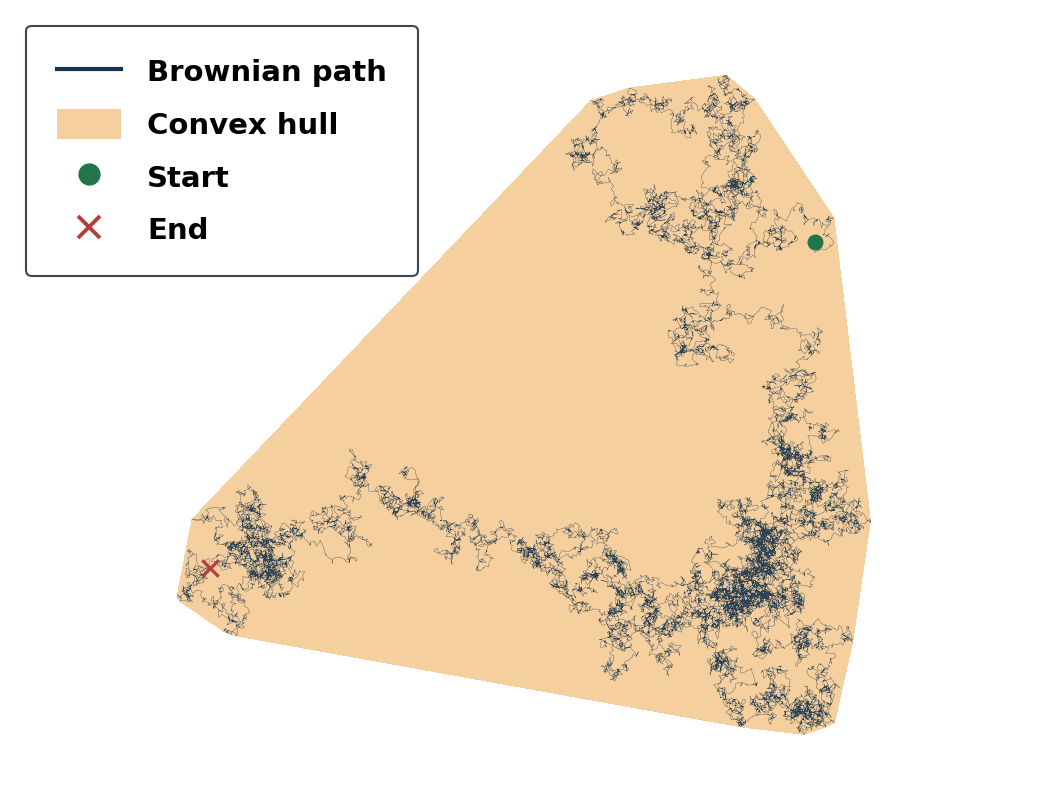}
    \caption{Convex hull $\conv(\mathcal K)$.}
    \label{fig:hull-comparison-convex}
  \end{subfigure}

  \caption{%
    Nested hulls of the same polygonal approximation $\mathcal{K}$ to a planar Brownian path on $[0,1]$. Reading from left to right and from top to bottom, the panels follow the inclusion order $\mathcal{K}\subset\hull(\mathcal{K})\subset\shull(\mathcal{K})\subset\strh(\mathcal{K})\subset\conv(\mathcal{K})$. The dark curve shows the path and the orange shading shows the corresponding hull; the green dot and red cross mark the starting and terminal points, respectively.}
  \label{fig:hull-comparison}
\end{figure}


\section{Hull definitions and properties}\label{sec:geometry}

In this section we precisely state the definitions of the four kinds of hulls studied in this paper and prove several properties such as the inclusion chain \eqref{eq:inclusions}. We stress that these are by no means the only hulls of Brownian motion that one can consider. For an example of a different type of hull, see Section 1.6 of \cite{Sobolev_balls} for computations of the expected intrinsic volumes of the \emph{zonoid hull} of $d$-dimensional Brownian motion and bridge.

In what follows, for $\boldsymbol{x},\boldsymbol{y}\in\mathbb{R}^2$, we use $[\boldsymbol{x}:\boldsymbol{y}]$ to denote the line segment joining $\boldsymbol{x}$ and $\boldsymbol{y}$. Moreover, for $\theta\in [0,2\pi)$, we write $\mathcal{R}(\theta)$ to denote the closed infinite ray emanating from the origin and going through the point $(\cos\theta,\sin\theta)$. Similarly, $\mathcal{R}_{\boldsymbol{x}}(\theta)$ is simply $\mathcal{R}(\theta)$ translated so that it emanates from $\boldsymbol{x}\in\mathbb{R}^2$. More precisely, we have
\[
[\boldsymbol{x}:\boldsymbol{y}] = \bigl\{\lambda \boldsymbol{x} + (1-\lambda)\boldsymbol{y} : 0 \leq \lambda \leq 1\bigr\},
\qquad 
\mathcal{R}(\theta)=\bigl\{\rho\,(\cos\theta,\sin\theta):\rho\geq 0\bigr\},
\]
\[
\text{and} \qquad
\mathcal{R}_{\boldsymbol{x}}(\theta)=\bigl\{\boldsymbol{r}+\boldsymbol{x}:\boldsymbol{r}\in \mathcal{R}(\theta)\bigr\}.
\]

We start by recalling the definitions and properties of the less exotic topological, star, and convex hulls.
\begin{definition}\label{def:topological_hull}
The \textbf{topological hull} of a compact set $\mathcal{K}\subset\mathbb{R}^2$, denoted by $\hull(\mathcal{K})$, is the union of $\mathcal{K}$ together with all of the bounded connected components of $\mathbb{R}^2\setminus\mathcal{K}$. Equivalently, if $\mathcal{U}_\infty$ denotes the unique unbounded connected component of $\mathbb{R}^2\setminus\mathcal{K}$, then $\hull(\mathcal{K})=\mathbb{R}^2\setminus \mathcal{U}_\infty$.
\end{definition}
Clearly $\mathcal{K}\subset\hull(\mathcal{K})$. Another noteworthy property is that $\hull(\mathcal{K})$ inherits the compactness of $\mathcal{K}$. See \cite[Section 2.2]{star_hull} for proofs of this as well as other properties of the topological hull.

For the star hull, it will be worthwhile to define a more general version than what was described in the introduction. Here, instead of the origin, we specify an arbitrary ``center'' point $\boldsymbol{x}\in\mathbb{R}^2$, with respect to which the star hull is taken.
\begin{definition}\label{def:star_hull}
The \textbf{star hull} of a set $\mathcal{A}\subset\mathbb{R}^2$ with respect to the point $\boldsymbol{x}\in\mathbb{R}^2$ is the set
\begin{align*}
\strh_{\boldsymbol{x}}(\mathcal{A})&:=\bigcup_{\boldsymbol{y} \in \mathcal{A}} [\boldsymbol{x} : \boldsymbol{y}]\\
&=\{\boldsymbol{x}+\lambda(\boldsymbol{y}-\boldsymbol{x}):0\leq \lambda\leq 1\text{ and }\boldsymbol{y}\in\mathcal{A}\}.
\end{align*}
In case the star hull is taken with respect to the origin, we suppress the point and write $\strh(\mathcal{A})$.
\end{definition}
It is clear that $\mathcal{A}\subset\strh_{\boldsymbol{x}}(\mathcal{A})$, and the next proposition shows that the star hull preserves compactness in the sense that $\strh_{\boldsymbol{x}}(\mathcal{K})$ is compact for any $\boldsymbol{x}\in\mathbb{R}^2$ whenever $\mathcal{K}\subset\mathbb{R}^2$ is compact. 
\begin{proposition}\label{prop:star_compactness}
If $\mathcal{K} \subset \mathbb{R}^2$ is compact, then $\strh_{\boldsymbol{x}}(\mathcal{K})$ is also compact for all $\boldsymbol{x}\in\mathbb{R}^2$.
\end{proposition}

\begin{proof}
Fix $\boldsymbol{x}\in\mathbb{R}^2$, and consider the continuous map $f : [0,1]\times \mathbb{R}^2 \to \mathbb{R}^2$ given by $f(\lambda,\boldsymbol{y}) = \boldsymbol{x} + \lambda (\boldsymbol{y}-\boldsymbol{x})$. Since $[0,1]\times\mathcal{K}$ is compact, the image $f([0,1]\times\mathcal{K})=\strh_{\boldsymbol{x}}(\mathcal{K})$ is also compact.
\end{proof}

Next, we recall the definition of the familiar convex hull. As we are working in the plane, it is convenient to define the convex hull via Carath\'{e}odory's theorem; see \cite[Theorem 1.1.4]{Schneider}. 

\begin{definition}\label{def:conv_hull}
The \textbf{convex hull} of a set $\mathcal{A}\subset\mathbb{R}^2$ is the set
\begin{equation*}
\conv(\mathcal{A}):=\mleft\{ \sum_{i=1}^3\lambda_i \boldsymbol{x}_i:\lambda_i\geq 0,\,\sum_{i=1}^3\lambda_i=1,\text{ and }\boldsymbol{x}_i\in\mathcal{A}\mright\}.
\end{equation*}
\end{definition}
Similarly to the topological and star hulls, it is obvious that $\mathcal{A}\subset\conv(\mathcal{A})$. Moreover, it is well known that the convex hull of a compact planar set is itself compact; see \cite[Section 1.1]{Schneider} for this and other properties of convex hulls.

\todo{mention visibility problems from stochastic geometry}

Moving on to the sight hull, our original interest in studying such an object stemmed from a desire to bound the expected area of the topological hull of planar Brownian motion. It seems that the idea for this approach was first proposed by Didier Piau in 2013 as a partial answer \cite{Did} to a question posted on Mathematics Stack Exchange. Indeed, a point $\boldsymbol{x}$ in the topological hull is necessarily disconnected from infinity by the trace, so the trace must also cut off every ray emanating from $\boldsymbol{x}$. By interpreting these rays as lines of sight, $\boldsymbol{x}$ sees the trace in every direction, and we say that $\boldsymbol{x}$ is in the sight hull. It follows that the topological hull is a subset of the sight hull, so the area of the latter is an upper bound for the area of the former. The following definition makes this informal description of the sight hull more precise.

\begin{definition}\label{def:sight_hull}
The \textbf{sight hull} of a set $\mathcal{A}\subset\mathbb{R}^2$ is the set
\[
\shull(\mathcal{A})
:=\mleft\{\boldsymbol{x}\in\mathbb{R}^2: \mathcal{R}_{\boldsymbol{x}}(\theta)\cap \mathcal{A}\neq \varnothing\text{ for all }\theta\in [0,2\pi) \mright\}.
\]
\end{definition}

Since $\mathcal{R}_{\boldsymbol{x}}(\theta)$ contains $\boldsymbol{x}$ for all $\theta\in [0,2\pi)$, it is clear that $\mathcal{A}\subset\shull(\mathcal{A})$. The sight hull also preserves compactness like the other hulls. We defer the proof of this claim to Section \ref{sec:sight_ray} where we introduce some equivalent constructions which had already appeared in the literature.


\subsection{Equivalence to Thurston's sight hull and the ray hull}\label{sec:sight_ray}

The informal description given above Definition \ref{def:sight_hull} makes it clear why we chose the moniker \emph{sight hull} for this object. However, we later learned that Bill Thurston had already used the same term for essentially the same thing in a 2010 MathOverflow post \cite{Thurston}. Thurston defined the sight hull of a closed set as the intersection of complements of rays disjoint from that set. While it's not clear if he meant the rays to be open or closed, Thurston's definition itself with open rays had been previously proposed six years earlier as the \emph{ray hull} of a closed set by the authors of \cite{ray_hull}. It is straightforward to check that for arbitrary planar sets, Thurston's definition with closed rays is equivalent to our Definition \ref{def:sight_hull}. The next proposition shows that when dealing with closed planar sets, the question of closed rays versus open rays is moot since the sight and ray hulls coincide.

\begin{proposition}
Let $\mathcal{C}\subset\mathbb{R}^2$ be a closed set, and let $\mathfrak{R}(\mathcal{C})$ denote the collection of all open rays that are disjoint from $\mathcal{C}$. Then we have
\begin{equation}\label{eq:ray_hull}
\bigcap_{\mathcal{R}\in\mathfrak{R}(\mathcal{C})}\mleft(\mathbb{R}^2\setminus \mathcal{R}\mright)=\shull(\mathcal{C}).
\end{equation}
Note that the left-hand side of \eqref{eq:ray_hull} is the ray hull of $\mathcal{C}$, as defined in \cite[Section 7]{ray_hull}.
\end{proposition}

\begin{proof}
First, suppose that $\boldsymbol{x}$ is not in the left-hand side of $\eqref{eq:ray_hull}$. Then $\boldsymbol{x}$ must be contained in some ray $\mathcal{R}\in\mathfrak{R}(\mathcal{C})$. Since $\mathcal{R}$ is an open ray, it follows that by chopping off the part of $\mathcal{R}$ below $\boldsymbol{x}$, we get for some $\theta\in [0,2\pi)$ a closed ray $\mathcal{R}_{\boldsymbol{x}}(\theta)$ that is contained in $\mathcal{R}$, and therefore disjoint from $\mathcal{C}$. Thus, $\boldsymbol{x}\notin \shull(\mathcal{C})$.

Conversely, suppose that $\boldsymbol{x}\notin \shull(\mathcal{C})$. Then there exists $\theta\in [0,2\pi)$ such that $\mathcal{R}_{\boldsymbol{x}}(\theta)$ is disjoint from $\mathcal{C}$. Since $\mathcal{C}$ is a closed set, we can extend the closed ray $\mathcal{R}_{\boldsymbol{x}}(\theta)$ a little beyond $\boldsymbol{x}$ to make an open ray $\mathcal{R}$ that is still disjoint from $\mathcal{C}$. Since $\mathcal{R}\in\mathfrak{R}(\mathcal{C})$ and $\boldsymbol{x}\in\mathcal{R}$, it follows that $\boldsymbol{x}$ is not in the left-hand side of $\eqref{eq:ray_hull}$.
\end{proof}

The next result expresses the sight hull as the intersection of star hulls with centers varying over all of $\mathbb{R}^2$, and is useful for proving the aforementioned claim that the sight hull preserves compactness. A similar result using different terminology was stated for the ray hull in \cite{ray_hull}.

\begin{lemma}\label{lem:sight_star}
Let $\mathcal{A}\subset\mathbb{R}^2$ be an arbitrary set, and let the star and sight hulls of $\mathcal{A}$ be defined as in Definitions \ref{def:star_hull} and \ref{def:sight_hull}, respectively. Then we have
\begin{equation}\label{eq:sight_star}
\shull(\mathcal{A})=\bigcap_{\boldsymbol{x}\in\mathbb{R}^2} \strh_{\boldsymbol{x}}(\mathcal{A}).
\end{equation}
\end{lemma}

\begin{proof}
First, suppose that $\boldsymbol{z}\in\shull(\mathcal{A})$. If $\boldsymbol{x}\in\mathbb{R}^2$ with $\boldsymbol{x}\neq\boldsymbol{z}$, then by definition, the closed ray $\{\boldsymbol{z}+\rho(\boldsymbol{z}-\boldsymbol{x}):\rho\geq 0\}$ must intersect $\mathcal{A}$ at some point $\boldsymbol{y}\in\mathcal{A}$. Hence, $\boldsymbol{x}$, $\boldsymbol{y}$, and $\boldsymbol{z}$ lie on the same line with $\boldsymbol{z}\in[\boldsymbol{x}:\boldsymbol{y}]$. If $\boldsymbol{x}=\boldsymbol{z}$, then $\boldsymbol{z}\in[\boldsymbol{x}:\boldsymbol{y}]$ trivially, so $\boldsymbol{z}\in\strh_{\boldsymbol{x}}(\mathcal{A})$ for all $\boldsymbol{x}\in\mathbb{R}^2$. 

Conversely, assume that $\boldsymbol{z}\notin\shull(\mathcal{A})$. Then there exists $\theta\in [0,2\pi)$ such that $\mathcal{R}_{\boldsymbol{z}}(\theta)$ is disjoint from $\mathcal{A}$. Take $\boldsymbol{x}=\boldsymbol{z}-(\cos\theta,\sin\theta)$. Since $\boldsymbol{z}\notin\mathcal{A}$ follows from our assumption, $\boldsymbol{z}\in\strh_{\boldsymbol{x}}(\mathcal{A})$ would imply $\boldsymbol{z}\in [\boldsymbol{x}:\boldsymbol{y}]$ for some $\boldsymbol{y}\in\mathcal{A}$ with $\boldsymbol{y}\in\mathcal{R}_{\boldsymbol{z}}(\theta)$, a contradiction. Therefore, we must also have $\boldsymbol{z}\notin\strh_{\boldsymbol{x}}(\mathcal{A})$, so that $\boldsymbol{z}$ is not in the right-hand side of \eqref{eq:sight_star}.
\end{proof}

Now we can prove the inclusion chain along with the fact that the sight hull preserves compactness.

\begin{lemma}\label{lem:inclusions}
Let $\mathcal{K}\subset\mathbb{R}^2$ be compact with $\boldsymbol{0}\in\mathcal{K}$. Then $\hull(\mathcal{K})$, $\shull(\mathcal{K})$, $\strh(\mathcal{K})$, and $\conv(\mathcal{K})$ are all compact sets with
\[
\mathcal{K}\subset \hull(\mathcal{K})\subset \shull(\mathcal{K})
\subset \strh(\mathcal{K})\subset \conv(\mathcal{K}).
\]
\end{lemma}

\begin{proof}
The compactness results for all but the sight hull have already been proved or referenced in Section \ref{sec:geometry}, and sight hull compactness follows from combining Lemma \ref{lem:sight_star} with Proposition \ref{prop:star_compactness}.

As for the inclusions, the first is an immediate consequence of Definition \ref{def:topological_hull}, and the last follows from Definition \ref{def:conv_hull} by taking $\boldsymbol{x}_2=\boldsymbol{0}$ and $\lambda_3=0$; see also \cite[Lemma 2.6]{star_hull}. It remains to prove the two inclusions involving the sight hull.

We first prove $\hull(\mathcal{K})\subset \shull(\mathcal{K})$. Towards this end, suppose that $\boldsymbol{z}\in\hull(\mathcal{K})$. If $\boldsymbol{z}\in\mathcal{K}$ also, then there is nothing to prove since $\mathcal{K}\subset\shull(\mathcal{K})$, so assume that $\boldsymbol{z}\notin\mathcal{K}$. Then $\boldsymbol{z}$ lies in a bounded connected component of $\mathbb{R}^2\setminus\mathcal{K}$. This precludes the existence of an infinite ray emanating from $\boldsymbol{z}$ that is disjoint from $\mathcal{K}$ since that would force the connected component containing $\boldsymbol{z}$ to be unbounded. It follows that $\boldsymbol{z}\in\shull(\mathcal{K})$ and the desired inclusion is proved.

Next we prove $\shull(\mathcal{K})\subset \strh(\mathcal{K})$. For this we suppose that $\boldsymbol{z}\notin\strh(\mathcal{K})$. Since $\boldsymbol{0}\in\mathcal{K}$, necessarily $\boldsymbol{z}\neq\boldsymbol{0}$. Hence, there exists a unique $\theta\in [0,2\pi)$ such that $\boldsymbol{z}=|\boldsymbol{z}|(\cos\theta,\sin\theta)$. The ray $\mathcal{R}_{\boldsymbol{z}}(\theta)$ is a subset of the closed ray $\mathcal{R}(\theta)$ which emanates from $\boldsymbol{0}$ and goes through $\boldsymbol{z}$. If $\mathcal{R}_{\boldsymbol{z}}(\theta)$ intersects $\mathcal{K}$ at some point $\rho\boldsymbol{z}$, $\rho\geq 1$, then we would have $\boldsymbol{z}\in[\boldsymbol{0}:\rho\boldsymbol{z}]\subset\strh(\mathcal{K})$, a contradiction. Hence, $\mathcal{R}_{\boldsymbol{z}}(\theta)\cap\mathcal{K}=\varnothing$, so $\boldsymbol{z}\notin\shull(\mathcal{K})$. This proves $\shull(\mathcal{K})\subset\strh(\mathcal{K})$.
\end{proof}

We record a further deterministic consequence of the inclusions in Lemma \ref{lem:inclusions}, which is needed for Theorem \ref{thm:radial_distance}. This concerns the \emph{radial functions} of the topological, sight, and star hulls. For $\theta \in [0,2\pi)$, the radial function of an arbitrary set $\mathcal{A}\subset\mathbb{R}^2$ is defined by
\begin{equation}\label{eq:radial_function}
r_\mathcal{A}(\theta) := \sup\{\rho \geq 0 : (\rho\cos\theta,\rho\sin\theta) \in \mathcal{A}\},
\end{equation}
with the convention that $\sup\{\varnothing\}=0$. 

\begin{lemma}\label{lem:radial-equality}
Let $\mathcal{K}\subset\mathbb{R}^2$ be compact with $\boldsymbol{0}\in\mathcal{K}$, and define the radial function as in \eqref{eq:radial_function}. Then the radial functions of $\mathcal{K}$, $\hull(\mathcal{K})$, $\shull(\mathcal{K})$, and $\strh(\mathcal{K})$ are all equal for each $\theta\in[0,2\pi)$.
\end{lemma}

\begin{proof}
By compactness, the greatest distance from the origin attained by a point of $\mathcal{K}$ along the ray $\mathcal{R}(\theta)$ is finite and attained. The star hull of $\mathcal{K}$ (with respect to the origin) consists of the line segments joining the origin to points of $\mathcal{K}$. In particular, $\strh(\mathcal{K})$ has the same furthest point along $\mathcal{R}(\theta)$ as $\mathcal{K}$ does. Hence, $r_\mathcal{K}(\theta)=r_{\strh(\mathcal{K})}(\theta)$ for all $\theta \in [0,2\pi)$; see also \cite[Proposition 2.2]{star_hull}. The result now follows from the inclusion chain in Lemma \ref{lem:inclusions}.
\end{proof}

Our next result concerns the measurability of the swallowing times and establishes that these are indeed stopping times. In what follows, we use $\mathfrak{C}_{\boldsymbol{0}}([0,t];\mathbb{R}^2)$ to denote the space of continuous functions from $[0,t]$ to $\mathbb{R}^2$ which start at the origin.
\begin{lemma}\label{lem:hull_measurability}
Fix $t>0$, and equip $\mathfrak{C}_{\boldsymbol{0}}([0,t];\mathbb{R}^2)\times\mathbb{R}^2$ with the product of the uniform and Euclidean topologies. Then we have that
\[
\mleft\{(\omega,\boldsymbol{z}):\boldsymbol{z}\in\conv\bigl(\omega([0,t])\bigr)\mright\},
\qquad
\mleft\{(\omega,\boldsymbol{z}):\boldsymbol{z}\in\strh\bigl(\omega([0,t])\bigr)\mright\},
\]
\[
\text{and}\qquad
\mleft\{(\omega,\boldsymbol{z}):\boldsymbol{z}\in\shull\bigl(\omega([0,t])\bigr)\mright\}
\]
are closed sets. Consequently, for each $\boldsymbol{z}\neq\boldsymbol{0}$, the three swallowing times defined in \eqref{eq:winding_swallowing} and \eqref{eq:star_swallowing} are stopping times with respect to the natural filtration of the planar Brownian motion $\boldsymbol{W}$.
\end{lemma}

\begin{proof}
Let $d$ denote the Euclidean distance from a point to a nonempty set, and let $d_H$ denote the Hausdorff metric on nonempty compact subsets of $\mathbb{R}^2$. By \cite[Lemma 2.1]{Wade_Xu}, after rescaling time to the interval $[0,1]$, we have
\[
d_H\mleft(\conv\bigl(\omega([0,t])\bigr),\conv\bigl(\eta([0,t])\bigr)\mright)\leq\|\omega-\eta\|_\infty
\]
for all $\omega,\eta\in\mathfrak{C}_{\boldsymbol{0}}([0,t];\mathbb{R}^2)$. Similarly, for every fixed $\boldsymbol{x}\in\mathbb{R}^2$, Definition \ref{def:star_hull} gives
\[
d_H\mleft(\strh_{\boldsymbol{x}}\bigl(\omega([0,t])\bigr),\strh_{\boldsymbol{x}}\bigl(\eta([0,t])\bigr)\mright)\leq\|\omega-\eta\|_\infty,
\]
as can be seen by comparing the points $(1-\lambda)\boldsymbol{x}+\lambda\omega(s)$ and $(1-\lambda)\boldsymbol{x}+\lambda\eta(s)$ for all $0\leq s\leq t$ and $0\leq\lambda\leq 1$.

For any two nonempty compact sets $\mathcal{K},\mathcal{L}\subset\mathbb{R}^2$ and $\boldsymbol{z},\boldsymbol{w}\in\mathbb{R}^2$, we have
\[
\bigl|d(\boldsymbol{z},\mathcal{K})-d(\boldsymbol{w},\mathcal{L})\bigr|\leq|\boldsymbol{z}-\boldsymbol{w}|+d_H(\mathcal{K},\mathcal{L}).
\]
Consequently, the preceding Hausdorff distance inequalities imply that the maps
\begin{align*}
(\omega,\boldsymbol{z})&\longmapsto d\mleft(\boldsymbol{z},\conv\bigl(\omega([0,t])\bigr)\mright),\\
(\omega,\boldsymbol{z})&\longmapsto d\mleft(\boldsymbol{z},\strh_{\boldsymbol{x}}\bigl(\omega([0,t])\bigr)\mright)
\end{align*}
are continuous on $\mathfrak{C}_{\boldsymbol{0}}([0,t];\mathbb{R}^2)\times\mathbb{R}^2$. Since the convex and star hulls of compact sets are compact, their membership sets are precisely the zero sets of these continuous maps and are therefore closed. Moreover, by Lemma \ref{lem:sight_star}, we have
\[
\mleft\{(\omega,\boldsymbol{z}):\boldsymbol{z}\in\shull\bigl(\omega([0,t])\bigr)\mright\}
=
\bigcap_{\boldsymbol{x}\in\mathbb{R}^2}
\mleft\{(\omega,\boldsymbol{z}):\boldsymbol{z}\in\strh_{\boldsymbol{x}}\bigl(\omega([0,t])\bigr)\mright\},
\]
which is also closed, proving the first assertion of the lemma.

Finally, if $t_n\to t$ in $[0,\infty)$, then by continuity of Brownian paths the maps $s\mapsto\boldsymbol{W}_{t_ns}$ converge uniformly on $[0,1]$ to the map $s\mapsto\boldsymbol{W}_{ts}$. Applying the first assertion of the lemma to these paths on $[0,1]$ shows that the set of membership times
\[
\mleft\{t\geq 0:\boldsymbol{z}\in\mathrm{XH}(\boldsymbol{W}_{[0,t]})\mright\}
\]
is closed for each $\mathrm{X}\in\{\mathrm{C,St,Si}\}$. Since the hulls are nondecreasing as functions of the underlying trace, we have
\begin{equation}\label{eq:membership-time}
\mleft\{T_\mathrm{X}(\boldsymbol{z})\leq t\mright\}
=\mleft\{\boldsymbol{z}\in\mathrm{XH}(\boldsymbol{W}_{[0,t]})\mright\}.
\end{equation}
Let $\mathcal{F}_t:=\sigma(\boldsymbol{W}_s:0\leq s\leq t)$. Since $(\boldsymbol{W}_s:0\leq s\leq t)$ is an $\mathcal{F}_t$-measurable random element of $\mathfrak{C}_{\boldsymbol{0}}([0,t];\mathbb{R}^2)$, the first assertion of the lemma implies that the event on the right-hand side of \eqref{eq:membership-time} is $\mathcal{F}_t$-measurable for $t>0$. The assertion also holds at $t=0$, since $\boldsymbol{z}\neq\boldsymbol{0}$. Thus, the three swallowing times are stopping times with respect to the natural filtration of $\boldsymbol{W}$.
\end{proof}

We next give two angular characterizations of convex- and sight-hull membership. Identify $\mathbb{R}^2$ with $\mathbb{C}$, and let $\gamma:[0,t]\to\mathbb{C}\setminus\{0\}$ be continuous. Choose a continuous argument $\vartheta:[0,t]\to\mathbb{R}$ satisfying $\gamma(s)=|\gamma(s)|e^{i\vartheta(s)}$ for all $0\leq s\leq t$. Such a choice is unique up to an additive integer multiple of $2\pi$, so the angular range
\[
\mathcal{A}_t:=\sup_{0\leq s\leq t}\vartheta(s)-\inf_{0\leq s\leq t}\vartheta(s)
\]
is well-defined.

\begin{lemma}\label{lem:angular-criteria}
Let $\gamma:[0,t]\to\mathbb{C}\setminus\{0\}$ be continuous and let $\mathcal{A}_t$ be defined as above. Then
\begin{enumerate}[label=(\roman*)]
\item $0\in\conv(\gamma([0,t]))$ if and only if $\mathcal{A}_t\geq\pi$;
\item $0\in\shull(\gamma([0,t]))$ if and only if $\mathcal{A}_t\geq 2\pi$.
\end{enumerate}
\end{lemma}

\begin{proof}
For \emph{(i)}, since $\gamma([0,t])$ is compact, so is its convex hull. Hence, by the strict separation theorem, the origin lies outside $\conv(\gamma([0,t]))$ if and only if the curve is contained in an open half-plane whose boundary passes through the origin. Equivalently, all directions of $\gamma$ lie in an open semicircle. Since $\vartheta$ is continuous, its image is an interval, so this is equivalent to $\mathcal{A}_t<\pi$.

For \emph{(ii)}, by definition, the origin belongs to the sight hull if and only if every ray emanating from the origin intersects the curve. Equivalently, the directions of $\gamma$ cover the entire unit circle. Since $\vartheta$ is continuous, its image is the interval $[\inf_{0\leq s\leq t}\vartheta(s),\sup_{0\leq s\leq t}\vartheta(s)]$, which contains representatives of every angle modulo $2\pi$ if and only if its length is at least $2\pi$, that is, $\mathcal{A}_t\geq 2\pi$.
\end{proof}

Since planar Brownian motion almost surely does not hit a prescribed point other than its starting point, Lemma \ref{lem:angular-criteria} may be applied almost surely after translating the target to the origin.

\begin{corollary}\label{cor:swallowing-angular}
Fix $\boldsymbol{z}\neq\boldsymbol{0}$ and let $\boldsymbol{Z}_t:=\boldsymbol{z}-\boldsymbol{W}_t$. Let $(\vartheta_t:t\geq 0)$ be a continuous argument of $\boldsymbol{Z}_t$. Then, almost surely,
\[
T_\mathrm{C}(\boldsymbol{z})=\inf\mleft\{t\geq 0:\sup_{0\leq s\leq t}\vartheta_s-\inf_{0\leq s\leq t}\vartheta_s=\pi\mright\},
\]
\[
T_\mathrm{Si}(\boldsymbol{z})=\inf\mleft\{t\geq 0:\sup_{0\leq s\leq t}\vartheta_s-\inf_{0\leq s\leq t}\vartheta_s=2\pi\mright\},
\]
\[
\text{and}\qquad
T_\mathrm{St}(\boldsymbol{z})=\inf\mleft\{t\geq 0:|\vartheta_t-\vartheta_0|=\pi\mright\}.
\]
\end{corollary}

\begin{proof}
The first two identities follow from Lemma \ref{lem:angular-criteria}, translation invariance of the convex and sight hulls, invariance under multiplication by $-1$, and continuity of the angular range. For the star hull, a point $\boldsymbol{z}\neq\boldsymbol{0}$ belongs to $\strh(\boldsymbol{W}_{[0,t]})$ if and only if the trace intersects the closed ray from $\boldsymbol{z}$ in the direction $\boldsymbol{z}/|\boldsymbol{z}|$. Equivalently, $\boldsymbol{Z}_{[0,t]}$ intersects the ray opposite to $\boldsymbol{Z}_0=\boldsymbol{z}$. By continuity of the argument, the first such time is the first time $|\vartheta_t-\vartheta_0|$ reaches $\pi$.
\end{proof}

\section{Angular range and the skew product}\label{sec:angular}

We recall two standard ingredients. Let $(\gamma_u:u\geq 0)$ be standard one-dimensional Brownian motion, and define its inverse-range time and its first exit time from a symmetric interval by
\begin{equation}\label{eq:inverse-range}
\rho_a:=\inf\mleft\{u\geq 0:\sup_{0\leq v\leq u}\gamma_v-\inf_{0\leq v\leq u}\gamma_v=a\mright\},\qquad
E_b:=\inf\mleft\{u\geq 0:|\gamma_u|=b\mright\},
\end{equation}
for all $a,b>0$. The classical Laplace transform formula for the first Brownian range time, due to Imhof \cite[p.~1012, following (2.3)]{MR799437}, gives
\[
\mathbb{E}[e^{-\lambda\rho_a}]=\frac{1}{\cosh^2(a\sqrt{2\lambda}/2)},\qquad \lambda\geq 0.
\]
Since $\mathbb{E}[e^{-\lambda E_{a/2}}]=1/\cosh(a\sqrt{2\lambda}/2)$, uniqueness of Laplace transforms yields
\begin{equation}\label{eq:inverse-range-identity}
\rho_a\stackrel{d}{=}E_{a/2}^{(1)}+E_{a/2}^{(2)},
\end{equation}
where $E_{a/2}^{(1)}$ and $E_{a/2}^{(2)}$ are independent copies of $E_{a/2}$. First range times of one-dimensional diffusions are studied systematically in \cite{Salminen_Vallois}.

Now let $\boldsymbol{Z}_t=\boldsymbol{e}_1-\boldsymbol{W}_t$ and identify this planar Brownian motion starting at $\boldsymbol{e}_1$ with a complex-valued process. Its skew-product representation is $\boldsymbol{Z}_t=\exp\{\beta_{\mathcal{H}_t}+i\gamma_{\mathcal{H}_t}\}$, where $\mathcal{H}_t=\int_0^t|\boldsymbol{Z}_s|^{-2}\D{s}$ and $\beta$ and $\gamma$ are independent standard one-dimensional Brownian motions starting at zero. The inverse clock is
\[
A_u:=\mathcal{H}^{-1}(u)=\int_0^u e^{2\beta_s}\D{s}.
\]
It is important that $u$ in \eqref{eq:inverse-range} is angular-clock time, whereas the swallowing times are ordinary planar times. Corollary \ref{cor:swallowing-angular} gives
\[
T_\mathrm{C}=A_{\rho_\pi},\qquad
T_\mathrm{Si}=A_{\rho_{2\pi}},\qquad
\text{and}\qquad T_\mathrm{St}=A_{E_\pi}
\]
almost surely under this representation.

We next give a common decomposition of the stopped clocks for the convex and sight hulls. For $0<a\leq 2\pi$, define
\[
\mathcal{W}_a:=\mleft\{re^{i\theta}:r>0,\ |\theta|<a/2\mright\},
\]
the wedge of opening angle $a$ symmetric about the positive real axis. Let $\tau_a$ denote the first exit time of planar Brownian motion from $\mathcal{W}_a$ starting at $\boldsymbol{e}_1$, and let $R_a$ be the modulus of the exit point. Let $\tau_a'$ be an independent copy of $\tau_a$, independent of $(\tau_a,R_a)$.

\begin{proposition}\label{prop:cone-decomposition}
For $0<a\leq 2\pi$, we have
\begin{equation}\label{eq:cone-decomposition}
A_{\rho_a}\stackrel{d}{=}\tau_a+R_a^2\tau_a'.
\end{equation}
In particular, $T_\mathrm{C}\stackrel{d}{=}\tau_\pi+R_\pi^2\tau_\pi'$ and $T_\mathrm{Si}\stackrel{d}{=}\tau_{2\pi}+R_{2\pi}^2\tau_{2\pi}'$. Moreover, $T_\mathrm{St}\stackrel{d}{=}\tau_{2\pi}$.
\end{proposition}

\begin{proof}
By \eqref{eq:inverse-range-identity}, $\rho_a\stackrel{d}{=}E_{a/2}^{(1)}+E_{a/2}^{(2)}$. Since $\rho_a$ depends only on the angular Brownian motion $\gamma$, which is independent of the Brownian motion $\beta$ appearing in the radial part, we may take $E_{a/2}^{(1)}$ and $E_{a/2}^{(2)}$ to be independent of $\beta$. Consequently, splitting the inverse clock at $E_{a/2}^{(1)}$ gives
\begin{align*}
A_{\rho_a}&\stackrel{d}{=}\int_0^{E_{a/2}^{(1)}}e^{2\beta_s}\D{s}
+\int_{E_{a/2}^{(1)}}^{E_{a/2}^{(1)}+E_{a/2}^{(2)}}e^{2\beta_s}\D{s}\\
&=\int_0^{E_{a/2}^{(1)}}e^{2\beta_s}\D{s}
+e^{2\beta_{E_{a/2}^{(1)}}}\int_0^{E_{a/2}^{(2)}}e^{2(\beta_{E_{a/2}^{(1)}+v}-\beta_{E_{a/2}^{(1)}})}\D{v}.
\end{align*}
We may realize $E_{a/2}^{(1)}$ as the first exit time of $\gamma$ from $(-a/2,a/2)$, so that it is a stopping time for the joint filtration generated by $(\beta,\gamma)$, and take $E_{a/2}^{(2)}$ independent of $(\beta,\gamma)$. Under the skew-product representation,
\[
\tau_a=\int_0^{E_{a/2}^{(1)}}e^{2\beta_s}\D{s},\qquad
R_a=e^{\beta_{E_{a/2}^{(1)}}}.
\]
By the strong Markov property, the process $(\beta_{E_{a/2}^{(1)}+v}-\beta_{E_{a/2}^{(1)}}:v\geq 0)$ is a standard Brownian motion independent of $(\tau_a,R_a)$ and of $E_{a/2}^{(2)}$. Hence, the final integral has the law of $\tau_a$ and is independent of $(\tau_a,R_a)$. This proves \eqref{eq:cone-decomposition}. The identities for $T_\mathrm{C}$ and $T_\mathrm{Si}$ follow by taking $a=\pi$ and $a=2\pi$, respectively. Finally, $A_{E_\pi}$ is the first exit time from $\mathcal{W}_{2\pi}$, proving the star-hull identity.
\end{proof}

For $a=\pi$, $\mathcal{W}_\pi$ is the right half-plane. For $a=2\pi$, $\mathcal{W}_{2\pi}=\mathbb{C}\setminus(-\infty,0]$ is the slit plane. We treat these two special cases separately.

\section{Convex-hull swallowing time}\label{sec:convex}

Proposition \ref{prop:cone-decomposition} gives
\begin{equation}\label{eq:convex-halfplane-decomp}
T_\mathrm{C}\stackrel{d}{=}\tau_\pi+R_\pi^2\tau_\pi',
\end{equation}
where $\tau_\pi$ is the first time planar Brownian motion $(X_t,Y_t)$ starting at $(1,0)$ hits the imaginary axis, $R_\pi=|Y_{\tau_\pi}|$, and $\tau_\pi'$ is an independent copy of $\tau_\pi$ independent of $(\tau_\pi,R_\pi)$.

\begin{proposition}\label{prop:beta-gamma}
Let $\mathsf{A}$ and $\mathsf{Z}$ be independent arcsine and standard normal random variables, respectively. Then
\[
T_\mathrm{C}\stackrel{d}{=}\frac{1}{\mathsf{A}\,\mathsf{Z}^2}.
\]
\end{proposition}

\begin{proof}
Since $\tau_\pi$ depends only on the first coordinate process $X$, which is independent of $Y$, the conditional law of $Y_{\tau_\pi}$ given $\tau_\pi=t$ is $\mathcal{N}(0,t)$. The classical first-passage density of $\tau_\pi$ is
\[
\mathbb{P}(\tau_\pi\in\D{t})=\frac{1}{\sqrt{2\pi t^3}}e^{-1/(2t)}\D{t},\qquad t>0.
\]
By changing variables, we deduce that $\tau_\pi^{-1}$ has the $\chi_1^2$ distribution. Hence, if $G_0,G_1,G_2$ are independent $\chi_1^2$ random variables, then
\[
(\tau_\pi,R_\pi^2,\tau_\pi')\stackrel{d}{=}\mleft(\frac{1}{G_0},\frac{G_2}{G_0},\frac{1}{G_1}\mright).
\]
Substituting into \eqref{eq:convex-halfplane-decomp} gives
\[
T_\mathrm{C}\stackrel{d}{=}\frac{1}{G_0}+\frac{G_2}{G_0G_1}
=\frac{G_1+G_2}{G_0G_1},\qquad
\text{and hence}\qquad T_\mathrm{C}^{-1}\stackrel{d}{=}G_0\frac{G_1}{G_1+G_2}.
\]
By the beta-gamma algebra, $G_1/(G_1+G_2)$ has the $\operatorname{Beta}(1/2,1/2)$ law, which is the arcsine law, and is independent of $G_0$. Since $G_0\stackrel{d}{=}\mathsf{Z}^2$, the result follows.
\end{proof}

The factorization in Proposition \ref{prop:beta-gamma} also gives explicit expressions for the Laplace transform and negative moments of $T_\mathrm{C}$. Let $H_b$ denote the first-passage time to level $b>0$ by a standard one-dimensional Brownian motion starting at zero. By Brownian scaling and the first-passage density, $H_b\stackrel{d}{=}b^2/\mathsf{Z}^2$. In particular, $\mathbb{E}[e^{-\lambda/\mathsf{Z}^2}]=e^{-\sqrt{2\lambda}}$ for all $\lambda\geq 0$. Writing $\mathsf{A}\stackrel{d}{=}\cos^2\Theta$, where $\Theta$ is uniform on $(0,\pi/2)$ and independent of $\mathsf{Z}$, and conditioning on $\Theta$ gives
\[
\mathbb{E}[e^{-\lambda T_\mathrm{C}}]=\frac{2}{\pi}\int_0^{\pi/2}\exp\mleft\{-\frac{\sqrt{2\lambda}}{\cos\theta}\mright\}\D{\theta},\qquad \lambda\geq 0.
\]
Moreover, independence and the standard beta and Gaussian moment formulas give, for $p\geq 0$,
\[
\mathbb{E}[T_\mathrm{C}^{-p}]=\mathbb{E}[\mathsf{A}^p]\,\mathbb{E}[|\mathsf{Z}|^{2p}]
=\frac{2^p\Gamma(p+1/2)^2}{\pi\Gamma(p+1)}.
\]

\section{Star- and sight-hull swallowing times}\label{sec:sight}

The star and sight cases correspond to $a=2\pi$ in Proposition \ref{prop:cone-decomposition}. The wedge $\mathcal{W}_{2\pi}$ is the slit plane $\mathbb{C}\setminus(-\infty,0]$. We identify the exit time and exit location using ray-hitting distributions from \cite{star_hull}.

For $\rho>0$, write $\mathcal{R}_{\rho\boldsymbol{e}_1}(0)=[\rho,\infty)\times\{0\}$ for the closed ray from $(\rho,0)$ along the positive horizontal axis. By Definition \ref{def:star_hull}, the first hitting time of this ray by $\boldsymbol{W}$ is $T_\mathrm{St}(\rho\boldsymbol{e}_1)$. Let $X_\rho$ denote the first coordinate of $\boldsymbol{W}_{T_\mathrm{St}(\rho\boldsymbol{e}_1)}$. We recall the following results from \cite{star_hull}.

\begin{proposition}\label{prop:ray-hitting-input}
For $\rho>0$, the hitting location $X_\rho$ has density
\begin{equation}\label{eq:X-density}
\mathbb{P}(X_\rho\in\D{x})=\frac{\sqrt{\rho}}{\pi x\sqrt{x-\rho}}\D{x},\qquad x>\rho.
\end{equation}
Conditionally on $X_\rho=x$, the hitting time $T_\mathrm{St}(\rho\boldsymbol{e}_1)$ has the law of $H_x$. Equivalently, for $\lambda\geq 0$,
\[
\mathbb{E}\mleft[e^{-\lambda T_\mathrm{St}(\rho\boldsymbol{e}_1)}\mid X_\rho\mright]=e^{-\sqrt{2\lambda}X_\rho}.
\]
In particular,
\begin{equation}\label{eq:X-lt}
\mathbb{E}[e^{-\mu X_1}]=\erfc(\sqrt{\mu}),\qquad \mu\geq 0.
\end{equation}
\end{proposition}

The last identity also follows by integrating \eqref{eq:X-density} with $\rho=1$. Indeed, for $\mu>0$, differentiation of the Laplace transform gives $-e^{-\mu}/\sqrt{\pi\mu}$, which is the derivative of $\erfc(\sqrt{\mu})$. Both functions equal $1$ at $\mu=0$.

\subsection{The star hull}

The hitting location has a simple representation in terms of the arcsine law. Indeed, \eqref{eq:X-density} and the substitution $x=\sec^2\theta$ show that $X_1\stackrel{d}{=}\sec^2\Theta$, where $\Theta$ is uniform on $(0,\pi/2)$. Consequently, $X_1^{-1}\stackrel{d}{=}\mathsf{A}$ for an arcsine random variable $\mathsf{A}$.

\begin{proposition}\label{prop:star-factor}
Let $\mathsf{A}$ and $\mathsf{Z}$ be independent arcsine and standard normal random variables, respectively. Then
\[
T_\mathrm{St}\stackrel{d}{=}\frac{1}{\mathsf{A}^2\,\mathsf{Z}^2}.
\]
\end{proposition}

\begin{proof}
By Proposition \ref{prop:ray-hitting-input}, conditionally on $X_1=x$, the law of $T_\mathrm{St}$ is that of $H_x\stackrel{d}{=}x^2/\mathsf{Z}^2$. Thus, we may take $\mathsf{Z}$ independent of $X_1$ to obtain $T_\mathrm{St}\stackrel{d}{=}X_1^2/\mathsf{Z}^2$. The assertion follows from the arcsine law of $X_1^{-1}$.
\end{proof}

For $\lambda\geq 0$, Proposition \ref{prop:ray-hitting-input} and \eqref{eq:X-lt} also give
\[
\mathbb{E}[e^{-\lambda T_\mathrm{St}}]=\mathbb{E}[e^{-\sqrt{2\lambda}X_1}]=\erfc\mleft((2\lambda)^{1/4}\mright).
\]
In addition, for $p\geq 0$, Proposition \ref{prop:star-factor} yields
\[
\mathbb{E}[T_\mathrm{St}^{-p}]=\mathbb{E}[\mathsf{A}^{2p}]\,\mathbb{E}[|\mathsf{Z}|^{2p}]
=\frac{2^p\Gamma(2p+1/2)\Gamma(p+1/2)}{\pi\Gamma(2p+1)}.
\]

\subsection{The sight hull}

If $\boldsymbol{Z}_t=\boldsymbol{e}_1-\boldsymbol{W}_t$, then its first exit from the slit plane occurs when $\boldsymbol{W}$ first hits $\mathcal{R}_{\boldsymbol{e}_1}(0)$. The exit modulus is $X_1-1$. Applying Proposition \ref{prop:cone-decomposition} yields the following reduction to a random first-passage level.

\begin{proposition}\label{prop:sight-decomposition}
Let $(T_\mathrm{St}',X_1')$ be an independent copy of $(T_\mathrm{St},X_1)$ and define
\begin{equation}\label{eq:D-definition}
D:=X_1+(X_1-1)X_1'.
\end{equation}
Then
\[
T_\mathrm{Si}\stackrel{d}{=}T_\mathrm{St}+(X_1-1)^2T_\mathrm{St}'.
\]
Conditionally on $(X_1,X_1')$, the random variable on the right-hand side has the law of $H_D$, or, equivalently,
\begin{equation}\label{eq:S-conditional-H}
\mathbb{E}\mleft[e^{-\lambda(T_\mathrm{St}+(X_1-1)^2T_\mathrm{St}')}\mid X_1,X_1'\mright]
=e^{-D\sqrt{2\lambda}},\qquad \lambda\geq 0.
\end{equation}
\end{proposition}

\begin{proof}
The distributional decomposition follows from Proposition \ref{prop:cone-decomposition} with $a=2\pi$. Conditionally on $X_1=x$ and $X_1'=y$, the times $T_\mathrm{St}$ and $T_\mathrm{St}'$ are independent with respective laws $H_x$ and $H_y$. Brownian scaling and the strong Markov property for independent first-passage times give
\[
H_x+(x-1)^2H_y\stackrel{d}{=}H_x+H_{(x-1)y}\stackrel{d}{=}H_{x+(x-1)y},
\]
where the two first-passage times in each sum are independent. This proves the conditional law and \eqref{eq:S-conditional-H}.
\end{proof}

\begin{proposition}\label{prop:sight-factors}
Let $\mathsf{A}_1,\mathsf{A}_2$ be independent arcsine random variables. The random variable $D$ in \eqref{eq:D-definition} satisfies
\begin{equation}\label{eq:Q-censored-cauchy}
D^{-1}\stackrel{d}{=}\frac{\mathsf{A}_1\mathsf{A}_2}{1+\mathsf{A}_2-\mathsf{A}_1}\stackrel{d}{=}\mathsf{A}\mleft(1\wedge\mathsf{C}^2\mright),
\end{equation}
where $\mathsf{A}$ and $\mathsf{C}$ are independent arcsine and standard Cauchy random variables, respectively. Consequently, for a standard normal random variable $\mathsf{Z}$ independent of $(\mathsf{A},\mathsf{C})$, we have
\[
T_\mathrm{Si}\stackrel{d}{=}\frac{1}{\mathsf{A}^2\mleft(1\wedge\mathsf{C}^2\mright)^2\mathsf{Z}^2}.
\]
\end{proposition}

\begin{proof}
Since $(X_1,X_1')\stackrel{d}{=}(\mathsf{A}_1^{-1},\mathsf{A}_2^{-1})$, \eqref{eq:D-definition} gives
\[
D\stackrel{d}{=}\frac{1}{\mathsf{A}_1}+\mleft(\frac{1}{\mathsf{A}_1}-1\mright)\frac{1}{\mathsf{A}_2}
=\frac{1+\mathsf{A}_2-\mathsf{A}_1}{\mathsf{A}_1\mathsf{A}_2},
\]
which proves the first identity in \eqref{eq:Q-censored-cauchy}.

For the second identity, we compare densities. Recall that the arcsine density on $(0,1)$ is $1/(\pi\sqrt{x(1-x)})$. For fixed $y\in(0,1)$, the map
\[
q=\frac{xy}{1+y-x},\qquad 0<x<1,
\]
is a strictly increasing bijection from $(0,1)$ onto $(0,1)$, with inverse and Jacobian
\[
x=\frac{q(1+y)}{q+y},\qquad \frac{\partial x}{\partial q}=\frac{y(1+y)}{(q+y)^2}.
\]
Moreover, $x(1-x)=qy(1-q)(1+y)/(q+y)^2$. Hence, the conditional density of the ratio in \eqref{eq:Q-censored-cauchy}, given $\mathsf{A}_2=y$, is
\[
\frac{\sqrt{y(1+y)}}{\pi(q+y)\sqrt{q(1-q)}},\qquad 0<q<1.
\]
Integrating against the arcsine density of $\mathsf{A}_2$ gives
\begin{equation}\label{eq:Q-density-initial}
\mathbb{P}(D^{-1}\in\D{q})=\frac{1}{\pi^2\sqrt{q(1-q)}}\int_0^1\frac{\sqrt{(1+y)/(1-y)}}{q+y}\D{y}\,\D{q},\qquad 0<q<1.
\end{equation}
To evaluate the integral, first substitute $t=\sqrt{(1-y)/(1+y)}$ and then use partial fractions to obtain
\begin{align*}
\int_0^1\frac{\sqrt{(1+y)/(1-y)}}{q+y}\D{y}
&=4\int_0^1\frac{\D{t}}{(1+t^2)(1+q-(1-q)t^2)}\\
&=2\int_0^1\frac{\D{t}}{1+t^2}+2(1-q)\int_0^1\frac{\D{t}}{1+q-(1-q)t^2}\\
&=\frac{\pi}{2}+\sqrt{1-q}\int_q^1\frac{\D{v}}{(q+v)\sqrt{1-v}},
\end{align*}
where the last equality follows by setting $v=1-(1-q)t^2$ in the second integral. Substituting into \eqref{eq:Q-density-initial}, we obtain
\begin{equation}\label{eq:Q-density}
\mathbb{P}(D^{-1}\in\D{q})=\mleft(\frac{1}{2\pi\sqrt{q(1-q)}}+\frac{1}{\pi^2\sqrt{q}}\int_q^1\frac{\D{v}}{(q+v)\sqrt{1-v}}\mright)\D{q},\qquad 0<q<1.
\end{equation}

Now, since $\mathsf{C}$ is standard Cauchy, $\mathsf{C}^2$ has density $1/(\pi\sqrt{v}(1+v))$ for $v>0$. Consequently, $1\wedge\mathsf{C}^2$ has mass $1/2$ at $1$ and density $1/(\pi\sqrt{v}(1+v))$ on $(0,1)$. By independence, the density of $\mathsf{A}(1\wedge\mathsf{C}^2)$ on $(0,1)$ is therefore
\begin{align*}
&\frac{1}{2\pi\sqrt{q(1-q)}}+\int_q^1\frac{1}{\pi\sqrt{v(1-v)}}\frac{1}{\pi\sqrt{q/v}(1+q/v)}\frac{\D{v}}{v}\\
&\qquad=\frac{1}{2\pi\sqrt{q(1-q)}}+\frac{1}{\pi^2\sqrt{q}}\int_q^1\frac{\D{v}}{(q+v)\sqrt{1-v}}.
\end{align*}
Comparison with \eqref{eq:Q-density} proves the second identity in \eqref{eq:Q-censored-cauchy}, since both random variables take values in $(0,1)$ almost surely.

Finally, Proposition \ref{prop:sight-decomposition} and $H_d\stackrel{d}{=}d^2/\mathsf{Z}^2$ give $T_\mathrm{Si}\stackrel{d}{=}D^2/\mathsf{Z}^2$ with $\mathsf{Z}$ independent of $D$. Substituting \eqref{eq:Q-censored-cauchy} completes the proof.
\end{proof}

Propositions \ref{prop:beta-gamma}, \ref{prop:star-factor}, and \ref{prop:sight-factors} together prove Theorem \ref{thm:swallowing-factorizations}.

\begin{remark}\label{rem:excursion-clock}
Let $H_1^{(1)},\ldots,H_1^{(4)}$ be independent first-passage times to level $1$ by standard one-dimensional Brownian motions. Since their reciprocals have the $\chi_1^2$ law, we have
\[
\frac{H_1^{(1)}}{H_1^{(1)}+H_1^{(2)}}\stackrel{d}{=}\mathsf{A},\qquad
\frac{H_1^{(3)}}{H_1^{(4)}}\stackrel{d}{=}\mathsf{C}^2.
\]
Consequently, \eqref{eq:Q-censored-cauchy} also gives
\begin{equation}\label{eq:Q-stable-clocks}
D^{-1}\stackrel{d}{=}\frac{H_1^{(1)}}{H_1^{(1)}+H_1^{(2)}}\frac{H_1^{(3)}}{H_1^{(3)}\vee H_1^{(4)}}.
\end{equation}
The sum in the first denominator produces the arcsine factor, whereas the maximum in the second produces the censoring. This connects the factorization with stable-$1/2$ first-passage clocks and the excursion decompositions of Vallois \cite{Vallois}; see also \cite{Tanre_Vallois} and the related independent factorizations in \cite{Bessel_arcsine}. Equation \eqref{eq:Q-stable-clocks} is a distributional representation, not a pathwise identification for the original planar Brownian motion.
\end{remark}

\begin{corollary}\label{cor:sight-transforms}
For $\lambda\geq 0$, we have
\[
\mathbb{E}[e^{-\lambda T_\mathrm{Si}}]=\frac{1}{\pi}\int_1^\infty\frac{e^{-\sqrt{2\lambda}x}\erfc\mleft((2\lambda)^{1/4}\sqrt{x-1}\mright)}{x\sqrt{x-1}}\D{x}.
\]
Equivalently,
\[
\mathbb{E}[e^{-\lambda T_\mathrm{Si}}]=\frac{2}{\pi}\int_0^{\pi/2}e^{-\sqrt{2\lambda}\sec^2\theta}\erfc\mleft((2\lambda)^{1/4}\tan\theta\mright)\D{\theta}.
\]
Moreover, for $p\geq 0$, with $\psi=\Gamma'/\Gamma$, we have
\begin{equation}\label{eq:sight-negative-moments}
\mathbb{E}[T_\mathrm{Si}^{-p}]=\frac{2^p\Gamma(p+1/2)\Gamma(2p+1/2)}{\pi\Gamma(2p+1)}\mleft(\frac{1}{2}+\frac{\psi(p+3/4)-\psi(p+1/4)}{2\pi}\mright).
\end{equation}
In particular, $\mathbb{E}[T_\mathrm{Si}^{-1}]=\frac{3}{8}-\frac{1}{2\pi}$.
\end{corollary}

\begin{proof}
By \eqref{eq:S-conditional-H}, conditioning on $X_1$ and applying \eqref{eq:X-lt} to $X_1'$ yields
\begin{align*}
\mathbb{E}[e^{-\lambda T_\mathrm{Si}}]
&=\mathbb{E}\mleft[e^{-\sqrt{2\lambda}X_1}\erfc\mleft((2\lambda)^{1/4}\sqrt{X_1-1}\mright)\mright].
\end{align*}
Integrating against \eqref{eq:X-density} proves the first transform formula. The substitution $x=\sec^2\theta$ gives the second.

For the moments, Proposition \ref{prop:sight-factors} and independence yield
\[
\mathbb{E}[T_\mathrm{Si}^{-p}]=\mathbb{E}[|\mathsf{Z}|^{2p}]\,\mathbb{E}[\mathsf{A}^{2p}]\,\mathbb{E}\mleft[\mleft(1\wedge\mathsf{C}^2\mright)^{2p}\mright].
\]
The first two factors are given by the standard Gaussian and beta moment formulas. The last factor equals
\[
\mathbb{E}\mleft[\mleft(1\wedge\mathsf{C}^2\mright)^{2p}\mright]=\frac{1}{2}+\frac{1}{\pi}\int_0^1\frac{x^{2p-1/2}}{1+x}\D{x}
=\frac{1}{2}+\frac{\psi(p+3/4)-\psi(p+1/4)}{2\pi},
\]
where the second equality follows from the standard digamma integral. Multiplying yields \eqref{eq:sight-negative-moments}. At $p=1$, the digamma recurrence and reflection formulas give $\psi(7/4)-\psi(5/4)=\pi-8/3$, proving the claimed value.
\end{proof}

\section{Radial distances and coverage functions for Brownian motion}\label{sec:BM-coverage}

We now prove the Brownian motion parts of Theorems 2 and 3. By rotational invariance, Brownian scaling, and \eqref{eq:membership-time}, for $\boldsymbol{z}\neq\boldsymbol{0}$ and $\mathrm{X}\in\{\mathrm{C,St,Si}\}$, we have
\begin{equation}\label{eq:BM-coverage-time}
c_\mathrm{X}^\mathrm{BM}(\boldsymbol{z})
=\mathbb{P}\mleft(T_\mathrm{X}\leq\frac{1}{|\boldsymbol{z}|^2}\mright).
\end{equation}
In the convex and star cases, the hulls are compact and starshaped with respect to the origin, so their coverage functions are also tails of their respective radial distances. More precisely, for $\rho>0$ and $\mathrm{X}\in\{\mathrm{C,St}\}$,
\[
\mathbb{P}\mleft(R_\mathrm{X}^\mathrm{BM}\geq\rho\mright)
=c_\mathrm{X}^\mathrm{BM}(\rho\boldsymbol{e}_1)=\mathbb{P}\mleft(T_\mathrm{X}^{-1/2}\geq\rho\mright).
\]
It follows from Theorem \ref{thm:swallowing-factorizations} that
\[
R_\mathrm{C}^\mathrm{BM}\stackrel{d}{=}\sqrt{\mathsf{A}}\,|\mathsf{Z}|,
\qquad R_\mathrm{St}^\mathrm{BM}\stackrel{d}{=}\mathsf{A}\,|\mathsf{Z}|.
\]
Moreover, Lemma \ref{lem:radial-equality} gives
\[
R_\mathrm{T}^\mathrm{BM}\,\stackrel{a.s.}{=}\,R_\mathrm{Si}^\mathrm{BM}\,\stackrel{a.s.}{=}\,R_\mathrm{St}^\mathrm{BM}.
\]
This proves all of the Brownian motion assertions in Theorem \ref{thm:radial_distance}. The convex-hull factorization recovers the fixed-direction radial law from \cite{Kabluchko}, but here it is deduced from the swallowing-time law.

To obtain the coverage functions of the convex and star hulls, we compute the densities of $R_\mathrm{C}^\mathrm{BM}$ and $R_\mathrm{St}^\mathrm{BM}$. Conditioning on $\mathsf{A}$ gives, for $x>0$,
\begin{align*}
\frac{\mathbb{P}(R_\mathrm{C}^\mathrm{BM}\in\D{x})}{\D{x}}
&=\frac{\sqrt{2}}{\pi^{3/2}}\int_0^1\frac{e^{-x^2/(2u)}}{u\sqrt{1-u}}\D{u}\\
&=\frac{\sqrt{2}}{\pi^{3/2}}e^{-x^2/4}\int_0^\infty e^{-(x^2/4)\cosh v}\D{v}\\
&=\frac{\sqrt{2}}{\pi^{3/2}}e^{-x^2/4}K_0\mleft(\frac{x^2}{4}\mright),
\end{align*}
where the second equality follows from the substitution $u=\sech^2(v/2)$ and the third from the integral representation of $K_0$. Similarly,
\begin{align*}
\frac{\mathbb{P}(R_\mathrm{St}^\mathrm{BM}\in\D{x})}{\D{x}}
&=\frac{\sqrt{2}}{\pi^{3/2}}\int_0^1\frac{e^{-x^2/(2u^2)}}{u^{3/2}\sqrt{1-u}}\D{u}\\
&=\frac{\sqrt{2}}{\pi^{3/2}}\int_1^\infty\frac{e^{-x^2v^2/2}}{\sqrt{v-1}}\D{v}\\
&=\frac{1}{\pi^{3/2}}e^{-x^2/4}\int_0^\infty e^{-(x^2/4)\cosh s}\cosh\mleft(\frac{s}{4}\mright)\D{s}\\
&=\frac{1}{\pi^{3/2}}e^{-x^2/4}K_{1/4}\mleft(\frac{x^2}{4}\mright),
\end{align*}
where the second and third equalities follow from $u=1/v$ and $v=\cosh(s/2)$, respectively. The two coverage formulas in Theorem \ref{thm:coverage} now follow by integrating the respective densities over $[|\boldsymbol{z}|,\infty)$. The star-hull density agrees with that in \cite[Theorem 1.7]{star_hull}.

For the sight hull, whose coverage function is not the tail of its radial distance, we use \eqref{eq:BM-coverage-time} and the representation $T_\mathrm{Si}\stackrel{d}{=}D^2/\mathsf{Z}^2$ from the proof of Proposition \ref{prop:sight-factors}, with independent $D$ and $\mathsf{Z}$. From \eqref{eq:Q-density} and the change of variables $q=1/x$, we obtain, for $x>1$,
\begin{align*}
\frac{\mathbb{P}(D\in\D{x})}{\D{x}}
&=\frac{1}{2\pi x\sqrt{x-1}}+\frac{1}{\pi^2 x^{3/2}}\int_{1/x}^1\frac{\D{v}}{(1/x+v)\sqrt{1-v}}\\
&=\frac{1}{2\pi x\sqrt{x-1}}+\frac{\arcosh x}{\pi^2 x\sqrt{x+1}},
\end{align*}
where the second equality follows from
\[
\int_{1/x}^1\frac{\D{v}}{(1/x+v)\sqrt{1-v}}
=2\int_0^{\sqrt{1-1/x}}\frac{\D{s}}{1+1/x-s^2}
=\frac{\sqrt{x}}{\sqrt{x+1}}\arcosh x.
\]
Conditioning on $D$ therefore yields
\begin{align*}
c_\mathrm{Si}^\mathrm{BM}(\boldsymbol{z})
&=\mathbb{P}\mleft(|\mathsf{Z}|\geq |\boldsymbol{z}|D\mright)\\
&=\frac{1}{2\pi}\int_1^\infty\frac{1}{x\sqrt{x-1}}\erfc\mleft(\frac{|\boldsymbol{z}|\,x}{\sqrt{2}}\mright)\D{x}\\
&\quad+\frac{1}{\pi^2}\int_1^\infty\frac{\arcosh x}{x\sqrt{x+1}}\erfc\mleft(\frac{|\boldsymbol{z}|\,x}{\sqrt{2}}\mright)\D{x}.
\end{align*}
The first integral, including its coefficient, is $\frac{1}{2}c_\mathrm{St}^\mathrm{BM}(\boldsymbol{z})$ by Proposition \ref{prop:ray-hitting-input} and \eqref{eq:BM-coverage-time}. This proves the sight-hull formula in Theorem \ref{thm:coverage}. At $\boldsymbol{z}=\boldsymbol{0}$, all three coverage functions equal $1$, and the integral formulas extend to this value by monotone convergence.

\section{Brownian bridge through drifted hull swallowing}\label{sec:bridge}

Let $(\boldsymbol{B}_t:0\leq t\leq 1)$ be standard planar Brownian bridge starting and ending at $\boldsymbol{0}$. We use the space-time representation
\begin{equation}\label{eq:bridge-space-time}
(\boldsymbol{B}_t:0\leq t<1)\stackrel{d}{=}\mleft((1-t)\boldsymbol{W}_{t/(1-t)}:0\leq t<1\mright).
\end{equation}
The following proposition expresses the coverage functions of the three bridge hulls in terms of the respective swallowing times and places at which swallowing occurs.

\begin{proposition}\label{prop:bridge-girsanov}
For $\mathrm{X}\in\{\mathrm{C,St,Si}\}$ and $\boldsymbol{z}\neq\boldsymbol{0}$, we have
\begin{equation}\label{eq:bridge-girsanov-general}
c_\mathrm{X}^\mathrm{BB}(\boldsymbol{z})=\mathbb{E}\mleft[\exp\mleft\{-\boldsymbol{z}\cdot\boldsymbol{W}_{T_\mathrm{X}(\boldsymbol{z})}-\frac{|\boldsymbol{z}|^2}{2}T_\mathrm{X}(\boldsymbol{z})\mright\}\mright].
\end{equation}
In particular, by Brownian scaling and rotational invariance,
\begin{equation}\label{eq:bridge-marked-transform}
c_\mathrm{X}^\mathrm{BB}(\boldsymbol{z})=\mathbb{E}\mleft[\exp\mleft\{-|\boldsymbol{z}|^2\boldsymbol{e}_1\cdot\boldsymbol{W}_{T_\mathrm{X}}-\frac{|\boldsymbol{z}|^4}{2}T_\mathrm{X}\mright\}\mright].
\end{equation}
\end{proposition}

\begin{proof}
First we justify the passage from the open time interval in \eqref{eq:bridge-space-time} to the full bridge hull. In the convex case, any convex combination giving $\boldsymbol{z}$ uses finitely many points of the trace, and the endpoint $\boldsymbol{B}_1=\boldsymbol{0}$ is already present at time $0$. In the star case, membership amounts to the trace intersecting the ray from $\boldsymbol{z}$ in the direction $\boldsymbol{z}/|\boldsymbol{z}|$, which does not contain the endpoint $\boldsymbol{B}_1$. Thus, in both cases, membership in the full bridge hull implies membership in the hull of some initial segment ending strictly before time $1$.

For the sight case, the bridge almost surely avoids $\boldsymbol{z}\neq\boldsymbol{0}$, by absolute continuity with respect to Brownian motion on every interval $[0,t]$ with $t<1$ and the fact that $\boldsymbol{B}_1=\boldsymbol{0}$. By time reversal and absolute continuity on initial segments, the projection of the bridge onto the line perpendicular to $\boldsymbol{z}$ takes both positive and negative values arbitrarily close to time $1$, almost surely. Since the bridge tends to $\boldsymbol{0}$, the angle about $\boldsymbol{z}$ thus takes values both above and below its terminal value arbitrarily close to time $1$. In particular, the maximum and minimum of the angle are both attained before time $1$. By Lemma \ref{lem:angular-criteria}, membership in the sight hull of the full bridge also implies membership in the sight hull of an initial segment ending strictly before time $1$, almost surely.

Now set $s=t/(1-t)$ in \eqref{eq:bridge-space-time}. For any $u\geq 0$ and $0\leq s\leq u$, we have
\[
\frac{\boldsymbol{W}_s}{1+s}-\boldsymbol{z}=\frac{\boldsymbol{W}_s-s\boldsymbol{z}-\boldsymbol{z}}{1+s}.
\]
Multiplying each vector from the target to a point of a set by a positive scalar does not change whether the origin is in the convex hull of the vectors, whether their directions cover the whole unit circle, or whether one of the vectors lies in a given closed ray from the origin. The first assertion follows by renormalizing convex combination weights, the second and third by invariance of directions (with zero vectors left unchanged). Therefore, for each of the three hulls, we have the deterministic equivalence
\[
\boldsymbol{z}\in\mathrm{XH}\mleft(\mleft\{\frac{\boldsymbol{W}_s}{1+s}:0\leq s\leq u\mright\}\mright)
\quad\Longleftrightarrow\quad
\boldsymbol{z}\in\mathrm{XH}\mleft(\{\boldsymbol{W}_s-s\boldsymbol{z}:0\leq s\leq u\}\mright).
\]
It follows from the preceding argument for the endpoint, the monotonicity of the hulls, and \eqref{eq:membership-time} that the bridge coverage probability is the probability that the process on the right, Brownian motion with drift $-\boldsymbol{z}$, eventually swallows $\boldsymbol{z}$.

On the canonical Wiener space, let $\mathbb{P}_{-\boldsymbol{z}}$ denote the law of Brownian motion with drift $-\boldsymbol{z}$. By Girsanov's theorem, its density with respect to $\mathbb{P}$ up to time $t$ is
\[
M_t:=\exp\mleft\{-\boldsymbol{z}\cdot\boldsymbol{W}_t-\frac{|\boldsymbol{z}|^2}{2}t\mright\}.
\]
Since $T_\mathrm{X}(\boldsymbol{z})$ is a stopping time, optional stopping at $T_\mathrm{X}(\boldsymbol{z})\wedge n$ gives
\[
\mathbb{P}_{-\boldsymbol{z}}\mleft(T_\mathrm{X}(\boldsymbol{z})\leq n\mright)
=\mathbb{E}\mleft[M_{T_\mathrm{X}(\boldsymbol{z})}\mathbbm{1}_{\{T_\mathrm{X}(\boldsymbol{z})\leq n\}}\mright].
\]
By Theorem \ref{thm:swallowing-factorizations} and Brownian scaling, $T_\mathrm{X}(\boldsymbol{z})<\infty$ almost surely under $\mathbb{P}$. Letting $n\to\infty$ and applying monotone convergence proves \eqref{eq:bridge-girsanov-general}. Joint Brownian scaling and rotational invariance of the respective swallowing time and place give \eqref{eq:bridge-marked-transform}.
\end{proof}

Proposition \ref{prop:bridge-girsanov} extends the Girsanov calculation for ray hitting in \cite{star_hull}. In the star case, $\boldsymbol{W}_{T_\mathrm{St}}=(X_1,0)$, so conditioning on $X_1$ and using Proposition \ref{prop:ray-hitting-input} and \eqref{eq:X-lt} gives
\[
c_\mathrm{St}^\mathrm{BB}(\boldsymbol{z})
=\mathbb{E}\mleft[e^{-2|\boldsymbol{z}|^2 X_1}\mright]
=\erfc\mleft(\sqrt{2}\,|\boldsymbol{z}|\mright).
\]
The corresponding expectations for the convex and sight hulls involve the angular range as well as the radial clock. We evaluate them in Appendix \ref{app:bridge-transform}, where we obtain
\[
c_\mathrm{C}^\mathrm{BB}(\boldsymbol{z})=|\boldsymbol{z}|^2 e^{-|\boldsymbol{z}|^2}\mleft(K_1(|\boldsymbol{z}|^2)-K_0(|\boldsymbol{z}|^2)\mright)
\]
and
\[
c_\mathrm{Si}^\mathrm{BB}(\boldsymbol{z})=\frac{1}{2}c_\mathrm{C}^\mathrm{BB}(\boldsymbol{z})+\frac{1}{2}c_\mathrm{St}^\mathrm{BB}(\boldsymbol{z})-\frac{|\boldsymbol{z}|}{\sqrt{2\pi}} E_1\mleft(2|\boldsymbol{z}|^2\mright).
\]
This proves Theorem \ref{thm:coverage} for $\boldsymbol{z}\neq\boldsymbol{0}$. The formulas extend continuously to $\boldsymbol{z}=\boldsymbol{0}$, where the coverage functions all equal $1$. Indeed, \eqref{eq:bridge-convex-positive} gives the convex-hull limit by monotone convergence, and the other limits follow from $\erfc(0)=1$ and $\lim_{x\downarrow 0}x E_1(2x^2)=0$.

We now finish the proof of Theorem \ref{thm:radial_distance}. For the convex and star hulls, the same geometric argument used for Brownian motion shows that their coverage functions are the tails of their radial distances. In particular, the star-hull coverage formula gives $R_\mathrm{St}^\mathrm{BB}\stackrel{d}{=}\frac{1}{2}|\mathsf{Z}|$. For the convex hull, the integral representation \eqref{eq:bridge-convex-positive} gives, for $\rho>0$,
\begin{align*}
\mathbb{P}\mleft(R_\mathrm{C}^\mathrm{BB}\geq\rho\mright)
&=\frac{1}{2}\int_0^\infty e^{-\rho^2(1+\cosh s)}\sech^2\mleft(\frac{s}{2}\mright)\D{s}\\
&=\int_0^1\exp\mleft\{-\frac{2\rho^2}{1-v^2}\mright\}\D{v}\\
&=\int_0^1\exp\mleft\{-\frac{\rho^2}{2u(1-u)}\mright\}\D{u}.
\end{align*}
The second equality follows from $v=\tanh(s/2)$, and the third from $v=2u-1$ and symmetry in $u$ about $1/2$. The last integral is the tail probability of $\sqrt{2\mathsf{U}(1-\mathsf{U})\mathsf{E}}$ for a uniform random variable $\mathsf{U}$ on $[0,1]$ and an independent exponential random variable $\mathsf{E}$ with mean $1$. Hence,
\[
R_\mathrm{C}^\mathrm{BB}\stackrel{d}{=}\sqrt{2\mathsf{U}(1-\mathsf{U})\mathsf{E}},
\]
recovering the distribution from \cite{Kabluchko}. Finally, Lemma \ref{lem:radial-equality} gives the claimed almost sure identities between $R_\mathrm{T}^\mathrm{BB}$, $R_\mathrm{Si}^\mathrm{BB}$, and $R_\mathrm{St}^\mathrm{BB}$.

\section{Expected hull areas}\label{sec:areas}

\begin{proof}[Proof of Theorem \ref{thm:expected_areas}]
For either process and each hull type $\mathrm{X}\in\{\mathrm{Si,St,C}\}$, rotational invariance, Tonelli's theorem, and polar coordinates give
\[
\mathbb{E}\mleft[\mathrm{area}\mleft(\mathrm{XH}(\boldsymbol{W}_{[0,1]})\mright)\mright]=2\pi\int_0^\infty\rho\,c_\mathrm{X}^\mathrm{BM}(\rho\boldsymbol{e}_1)\D{\rho},
\]
and similarly for the bridge with $c_\mathrm{X}^\mathrm{BB}$ in place of $c_\mathrm{X}^\mathrm{BM}$. In the convex and star cases, the hulls are starshaped with respect to the origin, so the coverage function is the tail of the radial distance. Thus, for $\mathrm{X}\in\{\mathrm{C,St}\}$, we have
\[
\mathbb{E}\mleft[\mathrm{area}\mleft(\mathrm{XH}(\boldsymbol{W}_{[0,1]})\mright)\mright]=\pi\mathbb{E}\mleft[(R_\mathrm{X}^\mathrm{BM})^2\mright],
\qquad
\mathbb{E}\mleft[\mathrm{area}\mleft(\mathrm{XH}(\boldsymbol{B}_{[0,1]})\mright)\mright]=\pi\mathbb{E}\mleft[(R_\mathrm{X}^\mathrm{BB})^2\mright].
\]
By Theorem \ref{thm:radial_distance}, independence, and the standard second moments of the normal and arcsine laws,
\[
\mathbb{E}\mleft[(R_\mathrm{C}^\mathrm{BM})^2\mright]=\mathbb{E}[\mathsf{A}]\,\mathbb{E}[\mathsf{Z}^2]=\frac{1}{2},\qquad
\mathbb{E}\mleft[(R_\mathrm{St}^\mathrm{BM})^2\mright]=\mathbb{E}[\mathsf{A}^2]\,\mathbb{E}[\mathsf{Z}^2]=\frac{3}{8}.
\]
Similarly, for the bridge,
\[
\mathbb{E}\mleft[(R_\mathrm{C}^\mathrm{BB})^2\mright]=2\mathbb{E}[\mathsf{U}(1-\mathsf{U})]\,\mathbb{E}[\mathsf{E}]=\frac{1}{3},\qquad
\mathbb{E}\mleft[(R_\mathrm{St}^\mathrm{BB})^2\mright]=\frac{1}{4}\mathbb{E}[\mathsf{Z}^2]=\frac{1}{4}.
\]
This proves the four expected areas of the convex and star hulls.

For the sight hull of Brownian motion, we use \eqref{eq:BM-coverage-time} to obtain
\begin{align*}
\mathbb{E}\mleft[\mathrm{area}\mleft(\shull(\boldsymbol{W}_{[0,1]})\mright)\mright]
&=2\pi\int_0^\infty\rho\,\mathbb{P}\mleft(T_\mathrm{Si}^{-1/2}\geq\rho\mright)\D{\rho}\\
&=\pi\mathbb{E}[T_\mathrm{Si}^{-1}]=\frac{3\pi}{8}-\frac{1}{2},
\end{align*}
where the last equality follows from Corollary \ref{cor:sight-transforms}. The bound on the expected topological-hull area follows immediately from Lemma \ref{lem:inclusions}.

For the sight hull of the bridge, Theorem \ref{thm:coverage} and the area formula in terms of coverage give
\begin{align*}
\mathbb{E}\mleft[\mathrm{area}\mleft(\shull(\boldsymbol{B}_{[0,1]})\mright)\mright]
&=\frac{\pi}{6}+\frac{\pi}{8}-\sqrt{2\pi}\int_0^\infty\rho^2 E_1(2\rho^2)\D{\rho}.
\end{align*}
By the definition of $E_1$ in Section \ref{sec:introduction} and Tonelli's theorem,
\[
\int_0^\infty\rho^2 E_1(2\rho^2)\D{\rho}
=\int_0^\infty\frac{e^{-u}}{u}\int_0^{\sqrt{u/2}}\rho^2\D{\rho}\D{u}
=\frac{\Gamma(3/2)}{3\cdot 2^{3/2}}.
\]
Substituting yields $\frac{\pi}{6}+\frac{\pi}{8}-\frac{\pi}{12}=\frac{5\pi}{24}$. Finally, the expected area of the topological hull of planar Brownian bridge is $\pi/5$ by \cite{Garban_Ferreras}.
\end{proof}


\appendix
\section{Marked range transforms and the bridge calculation}\label{app:bridge-transform}

We collect the analytic calculations used in Section \ref{sec:bridge}. Recall from Section \ref{sec:angular} that $\beta$ and $\gamma$ are independent standard one-dimensional Brownian motions, that $A_u=\int_0^u e^{2\beta_s}\D{s}$, and that $\rho_a$ is the first time the range of $\gamma$ reaches $a$. Write $\Gamma_a:=\gamma_{\rho_a}$ for the position of $\gamma$ at that time.

\begin{lemma}\label{lem:marked-range}
For $a>0$ and $\nu>0$, we have
\begin{equation}\label{eq:marked-range-transform}
\mathbb{E}\mleft[e^{-\nu^2\rho_a/2};\Gamma_a\in\D{x}\mright]
=\frac{\nu\sinh(\nu|x|)}{\sinh^2(a\nu)}\D{x},\qquad |x|<a.
\end{equation}
The law on the left is supported on $(-a,a)$.
\end{lemma}

\begin{proof}
For $0<x<a$, write $\sigma_y$ for the first time $\gamma$ reaches a level $y$. By the exit-time formula for one-dimensional Brownian motion,
\[
\mathbb{E}\mleft[e^{-\nu^2\sigma_x/2}\mathbbm{1}_{\{\sigma_x<\sigma_{x-a}\}}\mright]=\frac{\sinh(\nu(a-x))}{\sinh(a\nu)},
\]
where $\sigma_{x-a}$ is the first hitting time of $x-a$. By \cite[(2.1), p.~1012]{MR799437}, the density in $x>0$ of the position at the first range time, with the Laplace weight on that time, is the derivative with respect to $a$ of the left-hand side. Indeed, the event $\{\sigma_x<\sigma_{x-a}\}$ is the event that the range at $\sigma_x$ is less than $a$. Differentiating the right-hand side gives
\[
\frac{\partial}{\partial a}\frac{\sinh(\nu(a-x))}{\sinh(a\nu)}
=\frac{\nu\sinh(\nu x)}{\sinh^2(a\nu)}.
\]
Symmetry gives the same expression with $|x|$ for $-a<x<0$. There are no remaining atoms, as is also seen from the density of $\Gamma_a$ in \cite[(2.2), p.~1012]{MR799437}.
\end{proof}

Integrating \eqref{eq:marked-range-transform} over $(-a,a)$ gives $\sech^2(a\nu/2)$, in agreement with the Laplace transform of $\rho_a$ in Section \ref{sec:angular}.

For $q,t>0$ and $0<x<2\pi$, define
\[
g_q(t,x):=\mathbb{E}\mleft[\exp\mleft\{q e^{\beta_t}\cos x-\frac{q^2}{2}A_t\mright\}\mright].
\]
We use the following Kontorovich--Lebedev representation. For imaginary orders, the modified Bessel function in the statement is given by
\begin{equation}\label{eq:Ki-representation}
K_{i\nu}(q)=\int_0^\infty e^{-q\cosh s}\cos(\nu s)\D{s},\qquad q>0.
\end{equation}
In particular, $|K_{i\nu}(q)|\leq K_0(q)$ for real $\nu$.

\begin{lemma}\label{lem:KL}
For $q,t>0$ and $0<x\leq\pi$, we have
\begin{equation}\label{eq:g-KL}
g_q(t,x)=\frac{2}{\pi}\int_0^\infty e^{-\nu^2t/2}K_{i\nu}(q)\cosh(\nu(\pi-x))\D{\nu}.
\end{equation}
For $\pi<x<2\pi$, we have $g_q(t,x)=g_q(t,2\pi-x)$.
\end{lemma}

\begin{proof}
The Feynman--Kac operator for the $\beta$-coordinate is
\[
\frac{1}{2}\frac{\mathrm{d}^2}{\mathrm{d}y^2}-\frac{q^2}{2}e^{2y},
\]
whose generalized eigenfunctions are $K_{i\nu}(qe^y)$ with eigenvalue $-\nu^2/2$; see also \cite{Matsumoto_Yor} for the exponential functional of Brownian motion. By the Kontorovich--Lebedev inversion formula (see \cite[Section 10.43(v)]{DLMF}), the expectation
\[
\mathbb{E}\mleft[e^{-q^2A_t/2}f(qe^{\beta_t})\mright]
\]
for a bounded function $f$ with compact support in $(0,\infty)$ is
\begin{equation}\label{eq:KL-semigroup}
\frac{2}{\pi^2}\int_0^\infty e^{-\nu^2t/2}K_{i\nu}(q)\nu\sinh(\pi\nu)\mleft(\int_0^\infty K_{i\nu}(r)f(r)\frac{\D{r}}{r}\mright)\D{\nu}.
\end{equation}
For $f(r)=r^\delta$ with $\delta>0$, the same formula follows by first truncating $f$ to compact subintervals of $(0,\infty)$ and then using monotone convergence on the expectation side and dominated convergence on the integral side. The latter is justified by $|K_{i\nu}(r)|\leq K_0(r)$ and the integrability of $K_0(r)r^{\delta-1}$ over $(0,\infty)$, together with the Gaussian factor in $\nu$.

The Mellin transform of $K_{i\nu}$ (see \cite[Section 10.43]{DLMF}) gives
\[
\int_0^\infty K_{i\nu}(r)r^{\delta-1}\D{r}=2^{\delta-2}\Gamma\mleft(\frac{\delta+i\nu}{2}\mright)\Gamma\mleft(\frac{\delta-i\nu}{2}\mright).
\]
As $\delta\downarrow 0$, this converges for $\nu>0$ to $\pi/(2\nu\sinh(\pi\nu/2))$. The limit can be taken in \eqref{eq:KL-semigroup}: for $0<\delta\leq 1$, the recurrence for the gamma function and its integral representation give a bound of the form
\[
\mleft|\Gamma\mleft(\frac{\delta+i\nu}{2}\mright)\mright|^2\leq\frac{C}{\delta^2+\nu^2}
\]
for an absolute constant $C$. After multiplication by $\nu\sinh(\pi\nu)e^{-\nu^2t/2}$ this gives an integrable bound independent of $\delta$. On the expectation side, $(qe^{\beta_t})^\delta\leq 1+qe^{\beta_t}$ for $0<\delta\leq 1$, so dominated convergence applies there as well. Hence, we obtain
\[
g_q\mleft(t,\frac{\pi}{2}\mright)=\mathbb{E}[e^{-q^2A_t/2}]=\frac{2}{\pi}\int_0^\infty e^{-\nu^2t/2}K_{i\nu}(q)\cosh\mleft(\frac{\pi\nu}{2}\mright)\D{\nu}.
\]

For $0<x<\pi$, we also apply \eqref{eq:KL-semigroup} with $f(r)=e^{r\cos x}-1$. The extension from compactly supported functions is justified by truncation, since $e^{r\cos x}-1$ has a constant sign as a function of $r$ and
\[
\int_0^\infty K_0(r)|e^{r\cos x}-1|\frac{\D{r}}{r}<\infty.
\]
The needed transform is
\[
\int_0^\infty K_{i\nu}(r)(e^{r\cos x}-1)\frac{\D{r}}{r}
=\frac{\pi}{\nu\sinh(\pi\nu)}\mleft(\cosh(\nu(\pi-x))-\cosh\mleft(\frac{\pi\nu}{2}\mright)\mright).
\]
This identity follows by differentiation in $x$, using the standard integral
\[
\int_0^\infty e^{r\cos x}K_{i\nu}(r)\D{r}=\frac{\pi\sinh(\nu(\pi-x))}{\sin x\,\sinh(\pi\nu)},\qquad 0<x<\pi,
\]
and noting that the left-hand side of the preceding transform vanishes at $x=\pi/2$. The standard integral itself follows from \eqref{eq:Ki-representation} and the cosine transform of $(\cosh s-\cos x)^{-1}$. Substitution into \eqref{eq:KL-semigroup} and addition of $g_q(t,\pi/2)$ yield \eqref{eq:g-KL}. The formula at $x=\pi$ follows by dominated convergence, and the symmetry for $\pi<x<2\pi$ is immediate from the definition of $g_q$.
\end{proof}

Under the skew-product representation of $\boldsymbol{Z}_t=\boldsymbol{e}_1-\boldsymbol{W}_t$, for the thresholds $a=\pi$ and $a=2\pi$ corresponding to the convex and sight hulls, respectively, we have
\[
\boldsymbol{e}_1\cdot\boldsymbol{W}_{A_{\rho_a}}=1-e^{\beta_{\rho_a}}\cos(\Gamma_a).
\]
Taking $q=|\boldsymbol{z}|^2>0$ in \eqref{eq:bridge-marked-transform} and using independence of $\beta$ and $\gamma$ therefore gives
\begin{equation}\label{eq:Fa-g}
c_\mathrm{C}^\mathrm{BB}(\boldsymbol{z})=e^{-q}\mathbb{E}[g_q(\rho_\pi,\Gamma_\pi)],\qquad
c_\mathrm{Si}^\mathrm{BB}(\boldsymbol{z})=e^{-q}\mathbb{E}[g_q(\rho_{2\pi},\Gamma_{2\pi})].
\end{equation}
Here $g_q(t,x)$ is extended to negative $x$ by evenness; the endpoints $0$ and $\pm 2\pi$ are irrelevant since $\Gamma_a$ has a density.

\subsection*{The convex threshold $a=\pi$}

Combining Lemmas \ref{lem:marked-range} and \ref{lem:KL}, and using symmetry in $x$, we obtain
\begin{align*}
\mathbb{E}[g_q(\rho_\pi,\Gamma_\pi)]
&=\frac{4}{\pi}\int_0^\infty\frac{\nu K_{i\nu}(q)}{\sinh^2(\pi\nu)}\int_0^\pi\sinh(\nu x)\cosh(\nu(\pi-x))\D{x}\D{\nu}\\
&=2\int_0^\infty\frac{\nu K_{i\nu}(q)}{\sinh(\pi\nu)}\D{\nu}.
\end{align*}
Indeed, the inner integral equals $\frac{\pi}{2}\sinh(\pi\nu)$. This computation also justifies the interchange of expectation and integration by replacing $|K_{i\nu}(q)|$ with its bound $K_0(q)$; the resulting majorant $2K_0(q)\nu/\sinh(\pi\nu)$ is integrable.

Using \eqref{eq:Ki-representation} and the Fourier identity
\[
\int_0^\infty\frac{\nu\cos(\nu s)}{\sinh(\pi\nu)}\D{\nu}=\frac{1}{4}\sech^2\mleft(\frac{s}{2}\mright),
\]
we obtain the positive integral representation
\begin{equation}\label{eq:bridge-convex-positive}
c_\mathrm{C}^\mathrm{BB}(\boldsymbol{z})=\frac{1}{2}\int_0^\infty e^{-q(1+\cosh s)}\sech^2\mleft(\frac{s}{2}\mright)\D{s}.
\end{equation}
Fubini's theorem is applicable since $\nu/\sinh(\pi\nu)$ is integrable on $(0,\infty)$ and $q>0$. Integration by parts, using $(\tanh(s/2))'=\frac{1}{2}\sech^2(s/2)$ and $\sinh s\tanh(s/2)=\cosh s-1$, yields
\[
c_\mathrm{C}^\mathrm{BB}(\boldsymbol{z})=q e^{-q}\int_0^\infty e^{-q\cosh s}(\cosh s-1)\D{s}
=q e^{-q}(K_1(q)-K_0(q)).
\]

\subsection*{The sight threshold $a=2\pi$}

Applying Lemmas \ref{lem:marked-range} and \ref{lem:KL}, using symmetry in $x$, and splitting the integral at $\pi$, we likewise obtain
\begin{align*}
\mathbb{E}[g_q(\rho_{2\pi},\Gamma_{2\pi})]
&=\frac{4}{\pi}\int_0^\infty\frac{\nu K_{i\nu}(q)}{\sinh^2(2\pi\nu)}\int_0^{2\pi}\sinh(\nu x)\cosh(\nu(\pi-x))\D{x}\D{\nu}\\
&=\int_0^\infty K_{i\nu}(q)\mleft(\frac{\nu}{\sinh(\pi\nu)\cosh^2(\pi\nu)}+\frac{1}{\pi\cosh(\pi\nu)}\mright)\D{\nu}.
\end{align*}
The last equality follows by integrating the product of hyperbolic functions:
\[
\int_0^{2\pi}\sinh(\nu x)\cosh(\nu(\pi-x))\D{x}
=\pi\sinh(\pi\nu)+\frac{\sinh^2(\pi\nu)\cosh(\pi\nu)}{\nu}.
\]
As in the convex case, interchanging expectation and integration is justified by the integrability of the resulting majorant obtained by replacing $|K_{i\nu}(q)|$ by $K_0(q)$.

The Fourier identities
\[
\int_0^\infty\frac{\cos(\nu s)}{\cosh(\pi\nu)}\D{\nu}=\frac{1}{2}\sech\mleft(\frac{s}{2}\mright)
\]
and
\begin{align*}
\int_0^\infty\frac{\nu\cos(\nu s)}{\sinh(\pi\nu)\cosh^2(\pi\nu)}\D{\nu}
&=\frac{1}{4}\sech^2\mleft(\frac{s}{2}\mright)-\frac{1}{2\pi}\sech\mleft(\frac{s}{2}\mright)\\
&\quad+\frac{s}{4\pi}\sech\mleft(\frac{s}{2}\mright)\tanh\mleft(\frac{s}{2}\mright)
\end{align*}
now apply. The latter follows from the former, the Fourier identity used for the convex threshold, the algebraic identity
\[
\frac{1}{\sinh(\pi\nu)\cosh^2(\pi\nu)}=\frac{1}{\sinh(\pi\nu)}-\frac{\sinh(\pi\nu)}{\cosh^2(\pi\nu)},
\]
and integration by parts in $\nu$. Together with \eqref{eq:Ki-representation} and \eqref{eq:Fa-g}, they give
\begin{equation}\label{eq:bridge-sight-positive}
c_\mathrm{Si}^\mathrm{BB}(\boldsymbol{z})=\frac{1}{4}\int_0^\infty e^{-q(1+\cosh s)}\mleft(\sech^2\mleft(\frac{s}{2}\mright)+\frac{s}{\pi}\sech\mleft(\frac{s}{2}\mright)\tanh\mleft(\frac{s}{2}\mright)\mright)\D{s}.
\end{equation}
Here the first term in the integral gives $\frac{1}{2}c_\mathrm{C}^\mathrm{BB}(\boldsymbol{z})$ by \eqref{eq:bridge-convex-positive}. For the second, integration by parts gives
\begin{align*}
&\frac{e^{-q}}{4\pi}\int_0^\infty s e^{-q\cosh s}\sech\mleft(\frac{s}{2}\mright)\tanh\mleft(\frac{s}{2}\mright)\D{s}\\
&\qquad=\frac{e^{-q}}{2\pi}\int_0^\infty e^{-q\cosh s}\sech\mleft(\frac{s}{2}\mright)\D{s}
-\frac{q e^{-q}}{\pi}\int_0^\infty s e^{-q\cosh s}\sinh\mleft(\frac{s}{2}\mright)\D{s}\\
&\qquad=\frac{1}{2}\erfc(\sqrt{2q})-\frac{q e^{-q}}{\pi}\left.\frac{\partial K_\nu(q)}{\partial\nu}\right|_{\nu=1/2}.
\end{align*}
In the last equality, the first integral is evaluated by substituting $v=\sinh(s/2)$ and using $\int_0^\infty e^{-2qv^2}/(1+v^2)\D{v}=\frac{\pi}{2}e^{2q}\erfc(\sqrt{2q})$. The second integral is the order derivative of $K_\nu(q)$ at $\nu=1/2$, as follows by differentiating the integral representation given in Section \ref{sec:introduction}. The half-integer order derivative (see \cite[Section 10.38]{DLMF}) is
\[
\left.\frac{\partial K_\nu(q)}{\partial\nu}\right|_{\nu=1/2}=\sqrt{\frac{\pi}{2q}}e^q E_1(2q),
\]
where $E_1$ denotes the exponential integral function defined in Section \ref{sec:introduction}. Substituting this derivative into \eqref{eq:bridge-sight-positive} gives
\[
c_\mathrm{Si}^\mathrm{BB}(\boldsymbol{z})=\frac{1}{2}c_\mathrm{C}^\mathrm{BB}(\boldsymbol{z})+\frac{1}{2}\erfc(\sqrt{2q})-\sqrt{\frac{q}{2\pi}} E_1(2q),
\]
as required.


\section*{Declaration of generative AI and AI-assisted technologies}

\noindent
During the preparation of this work, the authors engaged in extensive discussions with ChatGPT as an interactive tool for exploring ideas, formulating potential approaches, and gaining heuristic insights. The tool contributed to the development of possible strategies and conceptual directions. The authors independently carried out all mathematical derivations, verified all results, and fully developed and wrote the manuscript. They take full responsibility for the correctness and content of the published article.

\bibliography{swallow_bib}
\bibliographystyle{amsplainabbrev}

\end{document}